\documentclass[pdflatex,sn-mathphys-num]{sn-jnl}

\usepackage{graphicx}%
\usepackage{multirow}%
\usepackage{amsmath,amssymb,amsfonts}%
\usepackage{amsthm}%
\usepackage{mathrsfs}%
\usepackage[title]{appendix}%
\usepackage{xcolor}%
\usepackage{textcomp}%
\usepackage{manyfoot}%
\usepackage{booktabs}%
\usepackage{algorithm}%
\usepackage{algorithmicx}%
\usepackage{algpseudocode}%
\usepackage{listings}%
\usepackage[all]{xy}%
\usepackage{braket}%

\theoremstyle{thmstyleone}%
\newtheorem{theorem}{Theorem}
\newtheorem{lemma}{Lemma}
\newtheorem{proposition}[theorem]{Proposition}%

\theoremstyle{thmstyletwo}%
\newtheorem{example}{Example}%
\newtheorem{remark}{Remark}%

\theoremstyle{thmstylethree}%
\newtheorem{definition}{Definition}%

\begin{document}

\title[Umbral Theory and the Stochastic Process Associated with the Bessel Operator]{Umbral Theory and Stochastic Process Associated with the Bessel Operator}


\author[1]{\fnm{Elena} \sur{Boguslavskaya}}\email{elena@boguslavsky.net}
\equalcont{These authors contributed equally to this work.}

\author[2]{\fnm{Vladimir V.} \sur{Kisil}}\email{v.kisil@leeds.ac.uk}
\equalcont{These authors contributed equally to this work.}

\author[3,4,5,6]{\fnm{Elina} \sur{Shishkina}}\email{ilina\_dico@mail.ru}
\equalcont{These authors contributed equally to this work.}

\affil[1]{\orgdiv{Department of Mathematics}, \orgname{Brunel University}, \orgaddress{\street{Kingston Lane}, \city{Uxbridge}, \postcode{UB8 3PH}, \country{United Kingdom}}}

\affil[2]{\orgdiv{School of Mathematics}, \orgname{University of Leeds}, \orgaddress{\street{Woodhouse Lane}, \city{Leeds}, \postcode{LS2 9JT}, \state{West Yorkshire}, \country{United Kingdom}}}

\affil[3]{\orgdiv{Department of Mathematical and Applied Analysis}, \orgname{Voronezh State University}, \orgaddress{\street{Universitetskaya pl. 1}, \city{Voronezh}, \postcode{394018}, \country{Russia}}}

\affil[4]{\orgdiv{Department of Applied Mathematics and Computer Modeling}, \orgname{Belgorod State National Research University (BelGU)}, \orgaddress{\street{Pobedy St., 85}, \city{Belgorod}, \postcode{308015}, \country{Russia}}}

\affil[5]{\orgdiv{Institute of Mathematics, Physics and Information Technology}, \orgname{Kadyrov Chechen State University}, \orgaddress{\street{A. Sheripova st., 32}, \city{Grozny}, \postcode{364024}, \country{Russia}}}

\affil[6]{\orgdiv{International Laboratory of Stochastic Analysis and its Applications}, \orgname{National Research University Higher School of Economics}, \orgaddress{\street{Pokrovsky Bulvar, 11}, \city{Moscow}, \postcode{109028}, \country{Russia}}}

\abstract{We connect umbral, Hankel transform, and probabilistic representations of the heat semigroup generated by half of the Bessel operator on the half-line for positive values of its parameter. On even polynomials, the Bessel operator acts as an annihilation operator in an umbral calculus. We construct a corresponding creation operator satisfying the Heisenberg commutation relation, and the lowering action gives a finite expansion for the heat evolution. The Hankel transform reduces the action of the Bessel heat semigroup on the weighted space of square-integrable functions to multiplication by a Gaussian factor in the spectral variable. The probabilistic representation expresses the semigroup as expectation under the transition law of the conservative Bessel process.
		For even monomial initial data, all three approaches give the same explicit solution in generalized Laguerre polynomials. We derive the Chapman-Kolmogorov relation and show that radial walks  converge to the  diffusion generated by half the Bessel operator. Also we derive the Bessel stochastic differential equation and show that the backward Laguerre polynomials give martingales along this diffusion. 
		As a consequence of the theory presented, and using a generalized Weierstrass transform, we obtain a reproducing kernel Hilbert space associated with the Bessel operator, whose norm we express in terms of the expansion coefficients.}




\maketitle

\section{Introduction}\label{sec1}

The Bessel operator
\begin{equation*}	B_\gamma = \frac{d^2}{dx^2} + \frac{\gamma}{x}\frac{d}{dx},
	\qquad x>0,\ \gamma\in\mathbb R,
\end{equation*}
is one of the most classical singular differential operators of mathematical physics.   
The Bessel operator admits a remarkably rich  algebraic structure that has only recently begun to be exploited systematically. We develop the umbral construction and connect it to the probabilistic descriptions.

We first describe an umbral calculus for $B_\gamma$ in the group-theoretic sense. The idea is to regard $B_\gamma$ as an annihilation operator acting on an umbral sequence  of even monomials, to introduce a creation operator   satisfying the Heisenberg commutation relation, and to realize the resulting Weyl algebra as a representation of the Heisenberg group.

Next we give the probabilistic interpretation and construct, for $\gamma{\,>\,}0$, the Bessel process of dimension $(\gamma{+}1)$. Applying a generalized Weierstrass transform within the framework of the theory presented, we obtain a reproducing kernel Hilbert space associated with the Bessel operator.

The earliest paper in which generalized translations associated with the Bessel operator were systematically studied is Delsarte's paper \cite{Delsarte38}. Foundational contributions to the theory of generalized translation were made in \cite{Levitan51a,Levitan73a}. Delsarte's method was used in \cite{Markett84} to derive product formulas for Bessel, Whittaker, and Jacobi functions, thereby explicitly constructing the kernels of generalized translation operators, and to extend this method to other special functions. In \cite{Chebli74}, generalized translation operators were studied, systematically establishing the connection between Sturm--Liouville operators and generalized translations and covering the Bessel case as a special instance. In \cite{Plat,Plat09}, the generalized translation generated by the Bessel operator was employed to define and study the modulus of smoothness and the corresponding approximation theory. An approximation approach using Neumann series for the Bessel operator and the corresponding equations was developed in \cite{Kravchenko01,Kravchenko02,Kravchenko03}.

The article is organized as follows.

Section~2 gives the definitions of   weighted   spaces and weighted distributions.
Section~3 develops the Weyl algebra action on even polynomials
and the Heisenberg group representation on a space of even entire
functions.   Generalized translation
then gives the addition theorem for the normalized Bessel functions.
Section~4 presents three representations of the  semigroup generated by $\tfrac12 B_\gamma$.
We also obtain polynomial solutions of the singular heat equation.
Section~5   proves the
Chapman--Kolmogorov relation, establishes the diffusion limit
of the radial random walk, and constructs the reproducing-kernel
Hilbert space associated with the Bessel operator.

The unifying theme is that the umbral, analytic, and probabilistic approaches  are  three languages for the Bessel heat semigroup. This point of view will be useful both to readers interested in the algebraic side of special functions and to those interested in the analytic and probabilistic properties of singular diffusions.

\section{Basic definitions}\label{sec2}

Let $\mathbb{R}_+{\,=\,}(0,\infty)$, $\overline{\mathbb{R}}_+{\,=\,}[0,\infty)$. In this article we deal with the \textit{singular Bessel differential operator} $B_{\gamma}$ of the form:
\begin{equation}
	\label{Bess0}
	B_{\gamma}=(B_{\gamma})_x=\frac{d^2}{d x^2}+\frac{\gamma}{x}\frac{d}{d x} = x^{-\gamma} \, \frac{d}{d x}\, x^{\gamma}\,\frac{d}{d x},\qquad x>0,\qquad \gamma>0.
\end{equation}

We define the space $C^m_{\mathrm{ev}}(\overline{\mathbb{R}}_+)$ as the set of functions $f{\,\in\,}C^m(\overline{\mathbb{R}}_+)$ whose even reflection to the whole space $\mathbb{R}$ is also $m$-times continuously differentiable.
Namely, the class $C^m_{\mathrm{ev}}(\overline{\mathbb{R}}_+)$ consists of all functions from $C^m(\overline{\mathbb{R}}_+)$ such that
$
\frac{d^{2k+1}f}{dx^{2k+1}}\bigg|_{x=0}=0
$
for all non-negative integers $k\leq \frac{m-1}{2}$.
In what follows, we will denote $C^m_{\mathrm{ev}}(\overline{\mathbb{R}}_+)$ by $C^m_{\mathrm{ev}}$.

We set
$
C^\infty_{\mathrm{ev}}(\overline{\mathbb{R}}_+)=\bigcap C^m_{\mathrm{ev}}(\overline{\mathbb{R}}_+),
$
where the intersection is taken over all finite $m$, and write $C^\infty_{\mathrm{ev}}(\overline{\mathbb{R}}_+)=C^\infty_{\mathrm{ev}}$.

The weighted Lebesgue space $ L^\gamma_p(\mathbb{R}_+){\,=\,}L^\gamma_p$ consists of all measurable functions $f$ on $\mathbb{R}_+$ for which the following norm is finite:
\begin{equation*}
	\|f\|_{p,\gamma}
	:= \left( \int\limits_0^\infty |f(x)|^{p} x^\gamma \, dx \right)^{1/p}<\infty,
	\qquad 1 \le p < \infty.
\end{equation*}

Let
$$
\mu_\gamma(f,t)={\rm{mes}}_\gamma\{x\in\mathbb{R}_+:\,|f(x)|>t\}=\int\limits_{\{x:\,\,|f(x)|>t\}^+}x^\gamma dx,
$$
where $\{x{:}|f(x)|{>}t\}^+{=}\{x{\in}\mathbb{R}_+{:}|f(x)|{>}t\}$.
Space $L_\infty^\gamma(\mathbb{R}_+) {=}L_\infty^\gamma$ is
the space of  all measurable in $\mathbb{R}^n_+$ functions even with respect to each variable $x_i$, $i=1,...,n$ for which the norm 
$$
||f||_{\infty,\gamma}:=\underset{x\in \mathbb{R}^n_+}{{\rm {ess\,sup}}_\gamma}|f(x)|
=\inf\limits_{a\in\mathbb{R}}\{\mu_\gamma(f,a)=0\}
$$
is finite.

As the space of test functions, we shall use the following subspace of rapidly decreasing functions:
$$
S_{\mathrm{ev}}
= \left\{ f \in C^\infty_{\mathrm{ev}}:
\sup_{x \in \mathbb{R}_+} \left| x^{\alpha} f^{(\beta)}(x) \right| < \infty
\quad \forall \alpha, \beta \in \mathbb{Z}_{+} \right\}.
$$

\begin{remark}
	All functions considered on the half-line $\mathbb{R}_+$ are assumed to admit an even extension to the whole real line.
	If $f$ admits a $C^2$ even extension across zero, then $f'(0)=0$
	and $\lim\limits_{x\to+0} \frac{f'(x)}{x}{\,=\,}f''(+0)$. Hence $B_\gamma f$
	extends continuously to zero with value $(\gamma+1)f''(+0)$.
	For instance,
	$$
	B_{\gamma}\big(\cos{x}\big)=\cos''{x}+\frac{\gamma}{x}\cos'{x}=-\frac{\gamma\sin(x)}{x}-\cos(x),
	$$
	which has a removable singularity at zero and thus extends to a continuous function on $\mathbb{R}$ once we set $B_{\gamma}(\cos{x})|_{x=0}=-(\gamma+1)$, whereas
	$$
	B_{\gamma}\big(\sin{x}\big)=\sin''{x}+\frac{\gamma}{x}\sin'{x}=\frac{\gamma\cos(x)}{x}-\sin(x)
	$$
	possesses a non-removable singularity at zero.
\end{remark}

The \textit{space of weighted generalized functions} $S_{\mathrm{ev}}'$ is a class of continuous linear functionals that map a set of test functions  $f\in  S_{\mathrm{ev}}$ into the set of real numbers.

Generalized functions $u\in S_{\mathrm{ev}}'$ acting by the formula
$$
(u,f)_\gamma=\int\limits_0^\infty u(x)f(x)x^\gamma\,\mathrm{d}x,
\qquad f\in S_{\mathrm{ev}}.
$$
will be called  \textit{regular weighted generalized functions}.
All other generalized functions  $u\in S_{\mathrm{ev}}'$ will be called  \textit{singular weighted generalized functions}.

Weighted delta-function $\delta_\gamma\in S'_{\mathrm{ev}}$ is defined by the equality   
$$
(\delta_\gamma,\varphi)_\gamma=\varphi(0),\quad \varphi(x)\in S_{\mathrm{ev}}.
$$
The role of the weight in $(\delta_\gamma,\varphi)_\gamma$ can be seen from the following approximation.
Let
$$
\omega_{\varepsilon}(x)=\left\{
\begin{array}{ll}
	C_\varepsilon\, e^{-\frac{\varepsilon^2}{\varepsilon^2-|x|^2}}, & |x|<\varepsilon; \\ 
	0, & |x|\geq\varepsilon,
\end{array}\right.
$$
where $C_\varepsilon$ is selected such that
$$
\int\limits_0^\infty \omega_{\varepsilon}(x) x^\gamma dx=1.
$$
Since
$$
\lim\limits_{\varepsilon\rightarrow+0}\int\limits_0^\infty \omega_{\varepsilon}(x)\varphi(x) x^\gamma dx=\varphi(0),\qquad \varphi\in S_{\mathrm{ev}}
$$
we have
$$
(\omega_{\varepsilon}(x),\varphi(x))_\gamma\rightarrow (\delta_{\gamma}(x),\varphi(x))_\gamma,\qquad \varepsilon\rightarrow+0,\qquad \varphi\in S_{\mathrm{ev}}.
$$
For convenience, we use the notation 
$$
(\delta_\gamma,\varphi)_\gamma=\int\limits_0^\infty\delta_\gamma(x)\varphi(x)x^\gamma dx=\varphi(0)
$$
and understand it in the sense of limit of delta-shaped sequence.

\section{Umbral framework for Bessel operator}
\label{sec:umbral-framework}

A finite calculus (the Rota-style umbral calculus) for Bessel operator was already introduced in~\cite{Cholewinski},
with analogues of the classical numerical and polynomial families for the Bessel operator.
Here we use a group theoretical flavour of  the umbral calculus from~\cite{Kisil23a}, which provides a discussion and further references on this topic.

\subsection{Representations of the Weyl algebra and the Heisenberg group on Bessel functions}
\label{sec:abstr-repr-weyl}

Let us denote the singular Bessel differential operator~\eqref{Bess0} as $\mathcal{Q}:=B_{\gamma}$ and  incorporate it in the following scheme:
	\begin{enumerate}
		\item
			The associated \emph{umbral sequence} $p_n$ is formed by even-order monomials
			\begin{equation}
				\label{eq:bessel-umbral-sequence}
				p_n(t)=\frac{\Gamma(\frac{\gamma+1}{2})}{4^n \, n!\,\Gamma(n+\frac{\gamma+1}{2})} \, t^{2n}
			\end{equation}
			with the tailored scaling by $\Gamma$ in the denominator such that:
			\begin{equation}
				\label{eq:hat-Q}
				\mathcal{Q} p_n =
				\left\{
				\begin{array}{ll}
					p_{n-1}, & \text{if } n>0;\\
					0,       & \text{if } n=0.
				\end{array}
				\right.
			\end{equation}
			We denote by $\texttt{E}$ an infinite-dimensional vector space spanned by $\{p_n\}$, $n{\,=\,}0,1,2,{\ldots}$.
		\item The \emph{creation} operator $\mathcal{P} : \texttt{E} \rightarrow \texttt{E} $ is defined by linearity and identities:
		\begin{equation*}
					\mathcal{P} t^{2n} = \frac{ t^{2(n+1)}}{2(2n+\gamma+1)} \quad \text{or analytically} \quad
			(\mathcal{P} f)(t)  = \frac{t^{1-\gamma}}{2} \int\limits_0^t s^{\gamma}\cdot f(s)\,{\rm d} s,
		\end{equation*}
		such that  the action on the umbral sequence is:
		\begin{equation}
			\label{eq:hat-P}
			\mathcal{P}  p_n = (n+1)p_{n+1}, \quad \text{ for } n=0,1,2,\ldots,
		\end{equation}
		\item  The \emph{umbral functional} $\ell_0$ on $\texttt{E}$ is the evaluation $\langle \ell_0,f\rangle = f(0)$ at $0$, which maps (due to $\Gamma$ in the numerator~\eqref{eq:bessel-umbral-sequence}) the umbral sequence to the Kronecker delta:
		\begin{equation}
			\label{eq:functional-h}
		\langle \ell_0,p_n\rangle = \delta_{0n} \,, \qquad \text{ for all } n=0,1,2,\ldots.
		\end{equation}
		
	\end{enumerate}

	The above operators $\mathcal{Q}$ and $\mathcal{P}$ satisfy  the \emph{Heisenberg commutation relation}  $[\mathcal{P} ,\mathcal{Q} ]{\,=\,}{-} I$ on $\texttt{E}=\operatorname{span}\{p_n\}$,  where   $[\mathcal P,\mathcal Q]=\mathcal P\mathcal Q-\mathcal Q\mathcal P$. Thus, the set $\{\mathcal{P} , \mathcal{Q} , - I\}$ forms a representation of the Weyl Lie algebra $\mathfrak{h}$ of the Heisenberg group  $\mathbb{H}$ and their \emph{ladder action} 
	can be visualised as follows:
	\begin{equation*}
			\xymatrix{ 0 
			&*+[o][F]{\ p_0\ } \ar@/^/[r]|-{\mathcal{P} } \ar[l]^{\mathcal{Q} }  
			&*+[o][F]{\ p_1\  }\ar@/^/[r]|-{\mathcal{P} } \ar@/^/[l]|-{\mathcal{Q} } 
			&*+[o][F]{\ p_2\ }\ar@/^/[r]|-{\mathcal{P} } \ar@/^/[l]|-{\mathcal{Q} }
			&*+[o][F]{\ p_3\ } \ar@/^/[r]|-{\mathcal{P} } \ar@/^/[l]|-{\mathcal{Q} } 
			&*+[o][F.]{\cdots}\ar@/^/@{..>}[l]|-{\mathcal{Q} }     \ar@/^/@{..>}[r]
			&\ \cdots\ 
			\ar@/^/@{..>}[l]
		}
	\end{equation*}
	
	A typical example of a one-parameter semigroup has the form
	\begin{equation}
		\label{eq:typical-semigroup}
		e^{tA}=\sum_{k=0}^\infty\frac{t^k A^k}{k!},
	\end{equation}
	for an operator  $A$, provided that this series converges in a suitable topology. We can use this for $\mathcal{Q}$  and $\mathcal{P}$ to obtain an action of the Heisenberg group:
	\begin{align}
		\label{eq:exp-hat-P}
		{\rm e}^{y \mathcal{Q} } p_n &= \sum_{k=0}^\infty \frac{y^k \mathcal{Q} ^k}{k!}\, p_n
		= \sum_{k=0}^n \frac{y^k }{k!}\, p_{n-k} ; \\
		\label{eq:exp-hat-Q}
		{\rm e}^{x \mathcal{P} } p_n &= \sum_{k=0}^\infty \frac{x^k \mathcal{P} ^k}{k!}\, p_n
		= \sum_{k=0}^\infty \binom{n+k}{k} x^k\,  p_{n+k} .
	\end{align}
	One may notice a difference between~\eqref{eq:exp-hat-P} and~\eqref{eq:exp-hat-Q}: the former is effectively a finite linear combination of $p_n$ and the latter is infinite. Thus, ${\rm e}^{y \mathcal{Q} }$ makes sense in the linear space $\texttt{E}$ itself, but ${\rm e}^{x \mathcal{P} }$ needs some additional structure, e.g. a topology to interpret~\eqref{eq:exp-hat-Q} as a convergent series. An undemanding resolution is the ``formal power series'' framework, that is a collection of all infinite series $f=\sum\limits_{n=0}^\infty a_n p_n$ with $f^{(k)} \rightarrow f$ if and only if $a_n^{(k)} \rightarrow a_n$ for all $n$. We will continue to loosely denote some topological extension of $\texttt{E}$ which supports expansions~\eqref{eq:exp-hat-P}--\eqref{eq:exp-hat-Q} by the same letter $\texttt{E}$.
	
	Once actions~\eqref{eq:exp-hat-P}--\eqref{eq:exp-hat-Q} are meaningful, they satisfy to  the \emph{Weyl commutator relation}: 
	\begin{displaymath}
		{\rm e}^{y \mathcal{Q} }\, {\rm e}^{x \mathcal{P} } = {\rm e}^{ xy}\, {\rm e}^{x \mathcal{P} }\,{\rm e}^{y \mathcal{Q} }.
	\end{displaymath}
	Thus, we have a representation of the (polarised) \emph{Heisenberg group} $\mathbb{H}$ of the form:
	\begin{equation}
		\label{eq:H-representation}
		\rho_{\texttt{E}}(s,x,y) =  {\rm e}^{- s}\,{\rm e}^{-y \mathcal{Q} }\, {\rm e}^{-x \mathcal{P} },
	\end{equation}
	with the composition law reflecting the multiplication on $\mathbb{H}$:
	\begin{equation*}
			\rho_{\texttt{E}}(s,x,y) \rho_{\texttt{E}}(s',x',y') = \rho_{\texttt{E}}(s+s'+xy',x+x',y+y'),
	\end{equation*}
	\begin{example}
		\label{ex:archetypal-polinom}
		Although there are endless implementations  of the above umbral scheme~\cite{Kisil23a} besides the considered Bessel operator, it is worth to mention here the \emph{archetypal model}%
		\index{archetypal model}%
		\index{model!archetypal }
		is the linear space of polynomials $\underline{\texttt{E}}$, say, in a variable $t$ with the monomial basis $\underline{p}_n(t) = \frac{1}{n!}t^n$. Then $\underline{\mathcal{Q}}= \frac{{\rm d}\ }{{\rm d} t}$, $\underline{\mathcal{P} }=  t I $ (the operator of multiplication by the variable) and $\langle\underline{\ell}_0,f\rangle = f(0)$ (the evaluation at $0$). An extension of $\underline{\texttt{E}}$ to a space of power series in $t$ with rapidly decreasing coefficients allows us to write the representation~\eqref{eq:H-representation} as:
		\begin{equation}
			\label{eq:schrodinger-repres}
			\rho(s,x,y) f(t) = {\rm e}^{-(s+x(t-y))} f(t-y),
		\end{equation}
		which is a cousin of the \emph{Schr\"odinger representation}. 
	\end{example}
	
	\subsection{Adjoint action, resolution of the identity and
		generating function}
	\label{sec:adjo-acti-resol}
	
	We define adjoint ladder operators $\texttt{E}^* \rightarrow \texttt{E}^*$ in the usual way:
	\begin{equation}
		\label{eq:adjoint-op-defn}
		\langle \mathcal{Q}^*\ell,f\rangle = \langle \ell,\mathcal{Q}f\rangle, \quad
		\langle \mathcal{P}^*\ell,f\rangle = \langle \ell,\mathcal{P}f\rangle \quad \text{ for all }
		f\in\texttt{E} \text{ and } \ell\in \texttt{E}^*.
	\end{equation}
	Then, the sequence $\{\ell_k\}_0^\infty\subset \texttt{E}^*$ is inductively produced  starting from the functional $\ell_0$~\eqref{eq:functional-h}:
	\begin{equation}
		\label{eq:functional-sequence}
		\ell_{n+1} = \frac{1}{n+1}\mathcal{Q} ^* \ell_n, \quad n=0,1,2,\ldots, \quad \text{ then} \quad \mathcal{P} ^* \ell_n = \ell_{n-1},\quad  n=1,2,\ldots.
	\end{equation}
	Note, that the passage to adjoint operators swaps the creation and annihilation roles of ladder operators with the umbral basis $\{\ell_k\}$ in $\texttt{E}^*$ and umbral functional $p_0^*(\ell){\,=\,}\langle\ell,p_0\rangle\in \texttt{E}^{**}$. 
	
	The properties~\eqref{eq:functional-h} and~\eqref{eq:adjoint-op-defn} imply bi-orthogonality of sequences $\{p_n\}_0^\infty$ and $\{\ell_k\}_0^\infty$:
	\begin{equation}
		\label{eq:bi-orthogonal}
	\langle \ell_k, p_n\rangle = \frac{1}{k!}\delta_{kn}.
	\end{equation}
	Therefore, we have the following \emph{resolution of the identity} written in the Dirac bra-ket notation:
	\begin{equation}
		\label{eq:resolution-identity}
		I=\sum_{k=0}^\infty k!\,\ket{p_k}\bra{\ell_k}, \qquad \text{ that is }
		\qquad
		f = \sum_{k=0}^\infty k!\, \langle \ell_k,f\rangle p_k, \qquad \text{ for all } f \in \texttt{E}.
	\end{equation}
	The last identity for $f=p_n$ directly follows from~\eqref{eq:bi-orthogonal} and then extends to all elements by linearity. The resolution of identity is also known as a \emph{reproducing kernel property}.

	Suppose we have two abstract representations $(\texttt{E}, \{p_n\}_0^\infty, \mathcal{Q} , \mathcal{P} , \ell_0)$ and $(\tilde{\texttt{E}}, \{\tilde{p}_n\}_0^\infty, \tilde{\mathcal{Q}} , \tilde{\mathcal{P}}, \tilde{\ell}_0)$. Then we may define the correspondence $\texttt{E}\rightarrow \tilde{\texttt{E}}$ 
	similarly to the resolution of identity~\eqref{eq:resolution-identity}: 
	\begin{equation} 
		\label{eq:Intertwining-E-E1}
		\mathcal{V}=\sum_{k=0}^\infty k! \, \ket{\tilde{p}_k}\bra{\ell_k}, \qquad \text{ that is }
		\qquad
		f = \sum_{k=0}^\infty k! \, \langle \ell_k,f \rangle \tilde{p}_k, \qquad \text{ for all } f \in \texttt{E}.
	\end{equation}
	Clearly, \eqref{eq:functional-sequence} implies $\mathcal{V}: p_k \mapsto \tilde{p}_k$ for all $k=0,1,2,\ldots$. Thus,  $\mathcal{V}$~\eqref{eq:Intertwining-E-E1} intertwines those two abstract representations.
	
	Similarly we can define \emph{generating function}
 between two representations $(\texttt{E}, \{p_n\}_0^\infty)$ and $(\tilde{\texttt{E}}, \{\tilde{p}_n\}_0^\infty)$:
	\begin{equation}
		\label{eq:generating-function}
		\phi(s,t) = \sum_{k=0}^\infty k! \, \tilde{p}_k(s) \, p_k(t), \qquad \text{ which intertwines } \quad  \mathcal{Q}_t \phi(s,t) =\tilde{\mathcal{P} }_s \phi(s,t).
	\end{equation}
	In most cases the generating function is taken for $(\tilde{\texttt{E} }, \{\tilde{p}_n\}_0^\infty)$ being the archetypal model $(\texttt{\underline{E}}{}, \{\underline{p}_n\}_0^\infty)$ from Ex.~\ref{ex:archetypal-polinom}, that is:
	\begin{equation}
		\label{eq:generating-function-archetypal}
		\phi(s,t) = \sum_{k=0}^\infty s^k p_k(t), \qquad \text{ such that } \quad \mathcal{Q} _t \phi(s,t) = s \phi(s,t).
	\end{equation}
	For the Bessel operator the generating function is $\phi(s,t)=i_{\frac{\gamma-1}{2}} (\sqrt{s}  t)$,
		where ${i}_{\nu}$ is the
		 \textit{normalized modified Bessel function of the first kind}  $i_\nu$ is defined by the formula
	\begin{equation}\label{FBess2}
		i_\nu(x) =\frac{2^\nu\Gamma(\nu+1)}{x^\nu}\,\,I_\nu(x)=\sum\limits_{m=0}^{\infty} \frac{\Gamma(\nu+1)}{m! \, \Gamma(m + \nu + 1)} \left( \frac{x}{2} \right)^{2m}, 
	\end{equation}
	where  $I_\nu$ is  modified Bessel function of the first kind.
	The another important function here is $j_\nu(x)=i_\nu(ix)$.
	Function ${j}_{\nu}$ is the {\it normalized  Bessel function of the first kind}  and
	\begin{equation}\label{FBess1}
		j_\nu(x) =\frac{2^\nu\, \Gamma(\nu+1)}{x^\nu}\,J_\nu(x) =  \sum\limits_{m=0}^{\infty} \frac{(-1)^m\Gamma(\nu+1)}{m! \, \Gamma(m + \nu + 1)} \left( \frac{x}{2} \right)^{2m}
		,
	\end{equation}
	with  $J_\nu$  is the  Bessel function of the first kind.
	
	To add analytic aspect here let us assume that for every fixed $s$ the generating function $F(s,t)$ belongs to some space $\texttt{V}$  as a function in the variable $t$. Furthermore, let a pairing $\langle \cdot,\cdot\rangle_a: \texttt{V} \times \texttt{V} \rightarrow \mathbb{R}$ makes $\mathcal{Q}$ self-adjoint:  $\langle \mathcal{Q}f,g\rangle_a = \langle f,\mathcal{Q}g\rangle_a$. Then the generating function defines the Fourier-type transform:
	\begin{equation}
		\label{eq:fourier-speacial}
		\mathcal{F}: f(t)\mapsto \hat{f}(s)= \langle  f(\cdot),F(s,\cdot)\rangle_a.
	\end{equation}
	Then, the self-adjoint properties of $\mathcal{Q} $  and the identity~\eqref{eq:generating-function} imply the following intertwining property:  
	\begin{equation}
		\label{eq:intertwine-generating}
		\mathcal{F}(\mathcal{Q}  f)(s) = \tilde{\mathcal{P} }_s  \mathcal{F}(f)(s).
	\end{equation}
	The Bessel operator is self-adjoint with respect to the inner product on $L^\gamma_2$:
	\begin{equation*}
		\langle f, g\rangle_\gamma = \int\limits_{0}^{\infty} f(t)\, \bar{g}(t)\, t^{\gamma}\, {\rm d} t,
	\end{equation*}
	this is especially explicit for the $B_\gamma$ in the second form in~\eqref{Bess0}. Thereafter, this pairing is invariant under the one-parameter semigroup  ${\rm e}^{{\rm i} yB_{\gamma}}$  with the generator  ${\rm i} B_\gamma$, or  to say it other way around---the semigroup is unitary in  $L^\gamma_2$.
	
	Correspondingly the transform~\eqref {eq:fourier-speacial} with the   function~$j_{\frac{\gamma-1}{2}}$ becomes the direct Hankel transform: 
	\begin{equation}\label{HanTr}
		(H_\gamma f )(\xi)=\widehat{f}(\xi)=\int\limits_{0}^{\infty} {j}_{\frac{\gamma-1}{2}} (x\xi)\,
		f(x)x^\gamma\,dx \qquad \text{for a function} \qquad f\in L_1^\gamma. 
	\end{equation}
	The intertwining property~\eqref{eq:intertwine-generating} for $H_\gamma$ read as follows:
	\begin{equation}\label{HanTrB}
		(H_\gamma B_\gamma f )(\xi)= 	-\xi^2(H_\gamma f )(\xi).
	\end{equation}
	Since the generating function~\eqref{eq:generating-function} is symmetric with respect to two representations $(\texttt{E}, \{p_n\}_0^\infty)$ and $(\tilde{\texttt{E}},\{\tilde{p}_n\}_0^\infty)$, it can be used as the kernel for the inverse Hankel transform as well:
	$$
	(H_\gamma^{-1} \widehat{f} )(x)=f(x)=\frac{2^{1-\gamma}}{\Gamma^2\left(\frac{\gamma+1}{2}\right)}\int\limits_{0}^{\infty} {j}_{\frac{\gamma-1}{2}} (x\xi)\,
	\widehat{f}(\xi)\,\xi^\gamma\,d\xi.
	$$
 
\subsection{Generalised translations for the Bessel operator}
\label{sec:gener-translations-bess}

The identity $\mathcal{Q}_t F(s,t) = s F(s,t)$~\eqref{eq:generating-function-archetypal} can be read in the sense, that the generating function  $F$ solves the  the eigenvalue problem:
\begin{equation}
	\label{eq:L-eigenvalue-problem}
	\begin{cases}
		\mathcal{Q}_t\phi(\lambda, t) = \lambda\, \phi(\lambda , t)\quad \text{ (where $\mathcal{Q}_t$ acts in variable $t$, $\lambda\neq0$)};\\
		\phi(\lambda, 0) = 1 .
	\end{cases}
\end{equation}
Then the umbral version for the \emph{generalised translation} $T_t^y$ proposed by Delsarte and extensively investigated by Levitan, cf. \cite{Levitan73a}, \cite[\S2.2]{SitnikShishkina19a}, \cite[\S3.4.3]{ShishkinaSitnik20a} is defined by:
\begin{equation}
	\label{eq:generalised-translation}
	( T_t^y f)(t)= \sum_{0}^{\infty}  \varphi_k(y)\, \mathcal{Q}^k f(t).
\end{equation}

By the nature of this definition the generalized translation $T_t^y$ is self-adjoint with respect to any pairing such that both $\mathcal{Q}$  and multiplication by $\phi_k$ are self-adjoint $\langle f,\mathcal{Q} g\rangle = \langle \mathcal{Q} f,g\rangle$ and  $\langle f,\phi_k g\rangle = \langle \phi_k f,g\rangle $. 

Also we immediately obtain a generalized binomial formula for $T_t^y$:
\begin{equation}
	\label{eq:generalised-binomial}
	( T_t^y \varphi_n)(t)= \sum_{k=0}^{\infty}  \varphi_k(y)\, \mathcal{Q}^k \varphi_n(t)= \sum_{k=0}^{n}  \varphi_k(y)\,  \varphi_{n-k}(t).
\end{equation}
Furthermore, the generalized translation of the generating function is:
\begin{equation}
	\label{eq:generalised-character-property}
	( T_t^y \phi)(\lambda,t) =\sum_{k=0}^{\infty}  \phi_k(y)\, \mathcal{Q}^k \phi(\lambda,t) = \sum_{k=0}^{\infty}  \phi_k(y)\, \lambda^k  \phi(\lambda,t)
	=\phi(\lambda,y)\,\phi(\lambda,t).
\end{equation}
That is, the generating function $\phi(s,t)$~\eqref{eq:generating-function-archetypal} is a character of the generalised translation~\eqref{eq:generalised-translation}. 

The explicit expansion~\eqref{eq:generalised-translation} of the generalized translation for the Bessel operator becomes:
\begin{equation}
	\label{generalisedtranslation}
	(\,^\gamma T^yf)(x)=   \sum_{n=0}^{\infty} \frac{\Gamma(\frac{\gamma+1}{2})\, y^{2n}} {4^n \, n!\,\Gamma(n+\frac{\gamma+1}{2})}  B_{\gamma}^n f(x).
\end{equation}
The operator $T^y$ without $\gamma$ refers to the abstract notion of a generalized translation, whereas $\,^\gamma T^y$ with $\gamma$signals the special case involving the Bessel operator.

Since the abstract generating function $\phi(s,t) = \sum\limits_{k} k! \, \tilde{p}_k(s) \, p_k(t)$~\eqref{eq:generating-function} is symmetric with respect to the both employed systems $(\texttt{E},\{p_n\}_0^\infty)$ and~$(\tilde{\texttt{E}},\tilde{p}_n\}_0^\infty)$. we can   write
\begin{equation}
	\label{eq:other-gen-shift}
	( \hat{T}_t ^\mu \phi)(\lambda,t) = \phi(\mu,t)\,\phi(\lambda,t) \qquad \text{for the translation}\quad 
	\hat{T}_t ^\mu = \sum_{k=0}^{\infty}  \tilde{\phi}_k(\mu)\, \mathcal{P}^k_t.
\end{equation}
Indeed, due to the intertwining property $\tilde{\mathcal{Q}}_\lambda  \phi(\lambda ,t) =\mathcal{P}_t \phi (\lambda ,t)$~\eqref{eq:generating-function} on the generating functions 
\begin{displaymath}
	( \hat{T}_t ^\mu \phi)(\lambda,t) =\sum_{k=0}^{\infty}  \tilde{\phi}_k(\mu)\, (\tilde{\mathcal{Q}}^k_\lambda  \phi)(\lambda,t),
\end{displaymath}
and the latter expression is equal to $\phi(\mu,t)\,\phi(\lambda,t)$ by the swap of $(\texttt{E},\{p_n\}_0^\infty)$ and~$(\tilde{\texttt{E}},\{\tilde{p}_n\}_0^\infty)$ in~\eqref{eq:generalised-character-property}. Guided by the archetypal example we call $\hat{T}_t ^\mu$~\eqref{eq:other-gen-shift} a \emph{generalized spectral  translation}. Note that while the generalized  translation ${T}_t ^y$ is defined solely through elements of the system  $(\texttt{E},\{p_n\}_0^\infty)$, the generalized spectral translation $\hat{T}_t ^y$ employs the basis $\{\tilde{p}_n\}_0^\infty$ of the complementary \emph{frequency space} $\tilde{\texttt{E}}$. 

The generalized translation in terms of the finite calculus~\cite{Cholewinski} can be realized as follows. Define the linear functional $\mathcal U$ in the formal umbral variable $\xi$ by
$$
\mathcal U(\xi^{2n})
=
\frac{(2n)!\,\Gamma\!\left(\frac{\gamma+1}{2}\right)}
{4^n n!\,\Gamma\!\left(n+\frac{\gamma+1}{2}\right)},
\qquad
\mathcal U(\xi^{2n+1})=0,\qquad n=0,1,2,\dots.
$$
On an arbitrary formal series
$
\sum\limits_{m=0}^{\infty} b_m \xi^m,
$
this functional acts linearly:
$$\mathcal U\!\left(\sum\limits_{m=0}^{\infty} b_m \xi^m\right)
=
\sum\limits_{n=0}^{\infty} b_{2n}\,\mathcal U(\xi^{2n}).
$$
Thus, the umbral representation of  the generalized translation $\,^\gamma T^y$ is 
$$
\,^\gamma T^y= \mathcal U\!\left(e^{\,y\,\xi\sqrt{B_\gamma}}\right)={}_0F_1\!\left(;\frac{\gamma+1}{2};\frac{y^2 B_\gamma}{4}\right),\qquad B_{\gamma}=\frac{d^2}{d x^2}+\frac{\gamma}{x}\frac{d}{d x},
$$
where ${}_0F_1(;a;z)
=\sum\limits_{n=0}^{\infty}
\frac{\Gamma(a)}{\Gamma(n+a)}\frac{z^n}{n!}$ is a confluent hypergeometric function.

The character property~\eqref{eq:generalised-character-property} for the Bessel function $j_{\frac{\gamma-1}{2}}$ is:
\begin{equation}\label{product}
	\,^\gamma T^y_xj_{\frac{\gamma-1}{2}}(x\xi) = j_{\frac{\gamma-1}{2}}(x\xi) \, j_{\frac{\gamma-1}{2}}(y\xi).
\end{equation}

For $\gamma>0$ and initial data $f$ admitting an even $C^2$
extension to $\mathbb R$, consider the Cauchy problem
\begin{equation*}
	\begin{cases}
		(B_\gamma)_x u(x,y) = (B_\gamma)_y u(x,y), & x,y>0,\\[4pt]
		u(x,0) = f(x), & x>0,\\[4pt]
		u_y(x,0) = 0, & x>0,
	\end{cases}
\end{equation*}
where $(B_\gamma)_x$ and $(B_\gamma)_y $ denote the Bessel operators \eqref{Bess0} acting on the variables $x$ and $y$, respectively.
In the class of solutions admitting a $C^2$ extension to
$\mathbb R^2$ that is even in each variable, the unique solution is
given by the angular integral below  \cite{Levitan51a}:
\begin{equation}\label{Tr}
	(\,^\gamma T^y f)(x)=(\,^\gamma T^y_x f)(x)  = C(\gamma) \int\limits_0^\pi f\!\left(\sqrt{x^2 + y^2 - 2xy\cos\varphi}\right) (\sin\varphi)^{\gamma-1}\,d\varphi,
\end{equation}
where the normalizing constant $C(\gamma)$ is given by
$
C(\gamma){\,=\,}\frac{\Gamma\!\left(\frac{\gamma+1}{2}\right)}{\sqrt{\pi}\,\Gamma\!\left(\frac{\gamma}{2}\right)}.
$
This constant ensures that $\,^\gamma T^y 1 = 1$.

For the generalized translation operator $\,^\gamma T^y$ the representation
\begin{equation}\label{Sdvog011}
	(\,^\gamma T^yf)(x){=}\frac{2^\gamma C(\gamma)}{(4xy)^{\gamma-1}}\int\limits_{|x-y|}^{x+y}zf(z)[(z^2-(x-y)^2)((x+y)^2-z^2)]^{\frac{\gamma}{2}-1}dz
\end{equation}
is valid for $x,y>0$.

The generalized translation is strongly continuous in $L^\gamma_p$ (see \cite{Plat}). Namely, if $f{\,\in\,}L^\gamma_p$ with $1{\,\le\,}p{\,<\,}\infty$, then the increment of the function under the generalized translation of the argument tends to zero in the $L^\gamma_p$-norm as the magnitude of the generalized translation tends to zero:
$$
\lim_{h \to 0} \|{}^\gamma T^h f - f \|_{p,\gamma} = 0
$$
for any function $f \in L^\gamma_p$.

The \textit{modulus of continuity of the generalized translation} is
\begin{equation}\label{MTr}
	\omega_r^\gamma(f) := \sup_{0 < h \le r} \left\| {}^\gamma T^h f - f \right\|_{p,\gamma}.
\end{equation}
For $f \in L^\gamma_p $, strong continuity of ${}^\gamma T^h$ on $L^\gamma_p$ gives 
$
\omega_r^\gamma(f) \to 0$  as $r \to 0$ (see \cite{Plat}).

 \subsection{Addition theorem for the normalized Bessel functions}

 The above abstract discussion of the generating functions and respective generalised translations  implies the following properties of the Bessel functions.

 \begin{enumerate}
 	\item Normalisation:  
 	\begin{displaymath}
 		{j}_{\frac{\gamma-1}{2}}(0)= \langle \ell_0,\phi\rangle = \sum_{k=0}^\infty s^k \langle \ell_0,p_k\rangle =1,\qquad {i}_{\frac{\gamma-1}{2}}(0)=1.
 	\end{displaymath}
 	\item Functions  $j_{\frac{\gamma-1}{2}}$ and $i_{\frac{\gamma-1}{2}}$    are eigenfunctions of operator  $B_\gamma$, cf.~\eqref{eq:L-eigenvalue-problem}:
 $$
 		(B_{\gamma})_x {j}_{\frac{\gamma-1}{2}}(\tau x) =-\tau^2 \, {j}_{\frac{\gamma-1}{2}}(\tau x),\qquad
 		(B_{\gamma})_x {i}_{\frac{\gamma-1}{2}}(\tau x) =\tau^2 \, {i}_{\frac{\gamma-1}{2}}(\tau x).
 $$
 	\item  The character property, cf.~\eqref{eq:generalised-character-property}:
$$
 		\,^\gamma T^y_xj_{\frac{\gamma-1}{2}}(x\xi) = j_{\frac{\gamma-1}{2}}(x\xi) \, j_{\frac{\gamma-1}{2}}(y\xi),\qquad
 		\,^\gamma T^y_xi_{\frac{\gamma-1}{2}}(x\xi) = i_{\frac{\gamma-1}{2}}(x\xi) \, i_{\frac{\gamma-1}{2}}(y\xi).
$$
 \end{enumerate}

 These properties are well known, see \cite{ShishkinaSitnik20a}. We prove the following property for the convenience of the reader.
 
 \begin{theorem}[Bessel Addition Theorem]\label{T01}	For the normalized Bessel functions $j_{\frac{\gamma-1}{2}}$ and $i_{\frac{\gamma-1}{2}}$ 
 	$$
 	j_{\frac{\gamma-1}{2}}(x \oplus y) = j_{\frac{\gamma-1}{2}}(x) \, j_{\frac{\gamma-1}{2}}(y),
 	\qquad
 	i_{\frac{\gamma-1}{2}}(x \oplus y) = i_{\frac{\gamma-1}{2}}(x) \, i_{\frac{\gamma-1}{2}}(y),
 	$$
 	where the generalized addition $\oplus$ is defined by
 	\begin{equation}
 		\label{eq:generalised-addition-bessel}
 		(x \oplus y)^{2n} = \sum_{m=0}^{n} \binom{n}{m} \,
 		\frac{\left( \frac{\gamma+1}{2} \right)^{(n)}}{\left( \frac{\gamma+1}{2} \right)^{(m)} \left( \frac{\gamma+1}{2} \right)^{(n-m)}} \,
 		x^{2m} y^{2(n-m)},\qquad n\in\mathbb{N}
 	\end{equation}
 	with $(x \oplus y)^{2n+1} = 0$  and $(a)^{(m)}$ be the rising factorial 
 	$$
 	(a)^{(m)} = a(a+1)(a+2)\cdots(a+m-1)=\frac{\Gamma(a+m)}{\Gamma(a)}, \qquad (a)^{(0)} = 1.
 	$$
 \end{theorem}
 \begin{proof}
 	Using the previously noted properties of the generating functions \eqref{eq:generating-function} and generalised translation we find:
 	\begin{align*}
 		\phi(\lambda,y)\,\phi(\lambda,t) & = [T_t^y \phi](\lambda,t) & \text{[by \eqref{eq:generalised-character-property}]}\\
 		& = T_t^y \sum_{k=0}^{\infty} \lambda^k \, \phi_k(t) =  \sum_{k=0}^{\infty} \lambda^k \, T_t^y\phi_k(t) \\ 
 		& =  \sum_{k=0}^{\infty} \lambda^k \, \sum_{m=0}^{k}  \phi_m(y) \, \phi_{k-m}(t) &\text{[by ~\eqref{eq:generalised-binomial}]}\\ 
 		& =  \sum_{k=0}^{\infty} \lambda^k  \phi_k(y \oplus t) = \phi(\lambda,y \oplus t),
 	\end{align*}
 	where generalised addition is defined by the binomial-type expression
 	\begin{displaymath}
 		\phi_k(y \oplus t)  =  \sum_{m=0}^{k}  \phi_m(y ) \, \phi_{k-m}(t).
 	\end{displaymath}
 	This formula produces~\eqref{eq:generalised-addition-bessel} for the monomials $t^{2k}$ in the heart of Bessel's sequence~\eqref{eq:bessel-umbral-sequence}. 
 \end{proof}
 
 Let us now give an finite calculus interpretation~\cite{Cholewinski} of the Theorem~\ref{T01}.
 One introduces an {\it umbral variable} $\phi$ (or $\gamma$) whose powers encode the rising factorials:
 $$
 \phi^{m}\;\equiv\;\left(\frac{\gamma+1}{2}\right)^{(m)}
 =\frac{\Gamma\!\left(\frac{\gamma+1}{2}+m\right)}{\Gamma\!\left(\frac{\gamma+1}{2}\right)},
 $$
 with the umbral evaluation (linear functional)
 $
 \left\langle \phi^{m}\right\rangle
 =\left(\frac{\gamma+1}{2}\right)^{(m)}.
 $
 The normalized Bessel functions then become ordinary-looking
 exponentials in this umbral variable:
 $$
 j_{\frac{\gamma-1}{2}}(x)
 =\sum_{m\ge 0}\frac{(-1)^{m}}{m!\,\phi^{m}}\left(\frac{x}{2}\right)^{2m}
 =\left\langle e^{-\frac{x^{2}}{4\phi}}\right\rangle
 $$
 and
 $$
 i_{\frac{\gamma-1}{2}}(x)
 =\sum_{m\ge 0}\frac{1}{m!\,\phi^{m}}\left(\frac{x}{2}\right)^{2m}
 =\left\langle e^{+\frac{x^{2}}{4\phi}}\right\rangle.
 $$
 The generalized addition "$\oplus$"\, 
 can be written  as an umbral convolution
 $$
 (x\oplus y)^{2n}
 =\sum_{m=0}^{n}\binom{n}{m}
 \frac{\phi^{n}}{\phi^{m}\phi^{\,n-m}}\,x^{2m}y^{2(n-m)}=\left\langle \phi^{-n}\,(x^{2}+y^{2})^{n}\,\phi^{n}\right\rangle,
 $$
 which is the binomial theorem for the umbral variable $\phi$ and umbral binomial coefficients
 $\binom{n}{m}_{\!\phi}=\frac{\phi^{n}}{\phi^{m}\phi^{\,n-m}}$.
 Therefore, Theorem \ref{T01} is exactly the statement that the umbral evaluation is
 multiplicative on exponentials $\left\langle e^{\pm\frac{x^{2}}{4\phi}}\right\rangle$:
 $$
 \left\langle e^{\pm \frac{x^{2}}{4\phi}}\,e^{\pm\frac{y^{2}}{4\phi}}\right\rangle
 =\left\langle e^{\pm\frac{x^{2}}{4\phi}}\right\rangle
 \left\langle e^{\pm\frac{y^{2}}{4\phi}}\right\rangle .
 $$
 
 \subsection{Generalised convolutions}
 \label{sec:gener-conv}
 
 Let $\langle \cdot,\cdot\rangle_a$ be a pairing on a space of functions on $\mathbb{R}$   such that the operators $\mathcal{Q}$  is self-adjoint:  $\langle u,\mathcal{Q}v\rangle_a=\langle \mathcal{Q}u,v\rangle_a$. Then, we define the \emph{generalized convolution} associated with the generalized  translation  by
 \begin{equation}
 	\label{eq:gen-conv-umbral}
 	f*g = \langle f(y),T^yg\rangle_a, \qquad \text{with pairing over the variable $y$}.
 \end{equation}
 In particular, the generalized convolution in the Bessel's settings with the generalised translation   $\,^\gamma {T}^y$~\eqref{generalisedtranslation} is  
 \begin{equation}\label{svertka}
 	(f*g)_\gamma(x)=\int\limits_{0}^{\infty}f(y)(\,^\gamma {T}^y g)(x) y^\gamma\:dy.
 \end{equation}

 \begin{lemma}
 	For a generalised convolution the following properties hold:
 	\begin{enumerate}
 		\item Associativity of the operator $\mathcal{Q}$:
 	$
  			(\mathcal{Q} f) * g = f* (\mathcal{Q} g).
$
 		\item Intertwining property of the generating function $\phi(s,t) = \sum\limits_{k} k! \, \tilde{p}_k(s) \, p_k(t)$~\eqref{eq:generating-function}:
 		\begin{equation}
 			\label{eq:generating-intertwining}
 			f *_t \phi(s,t)= (f\, \hat{*}_s\, \phi(s,t)),
 		\end{equation}
 		where the convolution in the left-hand side is defined through~\eqref{eq:gen-conv-umbral} with the generalised translation ${T}^y$ and the convolution in the right-hand side is
 		\begin{equation}
 			\label{eq:fourier-convolution}
 			f\,\hat{*}_s\,g = \langle f(y),\hat{\tilde{T}}^y_sg\rangle, \qquad \text{for the translation, cf. \eqref{eq:other-gen-shift}}\qquad \hat{\tilde{T}}^y_s =   \sum_{k=0}^{\infty}  {\phi}_k(y)\, \tilde{\mathcal{P}}^k_s.
 		\end{equation}
 		\item For the  Fourier-type transform $\hat{f}(s)= \langle \phi(s,\cdot),f(\cdot)\rangle$~\eqref{eq:fourier-speacial}  defined by the archetypal generating function $\phi(s,t)$ \eqref{eq:generating-function-archetypal} and pairing $\langle\cdot,\cdot\rangle$  which makes the generalised translation self-adjoint we have:
 		\begin{equation}
 			\label{eq:convolution-fourier}
 			(f*g)\,\hat{} = \hat{f} \cdot \hat{g}.
 		\end{equation}
 	\end{enumerate}
 \end{lemma}
 \begin{proof}
 	\begin{enumerate}
 		\item
 		Using the definition of the generalized translation \eqref{eq:generalised-translation} and self-adjointness of $\mathcal{Q}$:
 		\begin{align*}
 			f* (\mathcal{Q} g)  & = \langle f(y),T^y \mathcal{Q} g\rangle = \left\langle f(y),\sum_{k=0}^{\infty}  \phi_k(y)\, \mathcal{Q}^{k+1} g\right\rangle\\
 			& = \left\langle f(y),\sum_{j=1}^{\infty}  \phi_{j-1}(y)\, \mathcal{Q}^j g\right\rangle = \left\langle f(y),\sum_{j=0}^{\infty}  \mathcal{Q}_y \phi_{j}(y)\, \mathcal{Q}^j g \right\rangle\\
 			& = \left\langle \mathcal{Q}_y f(y),\sum_{j=0}^{\infty}  \phi_{j}(y)\, \mathcal{Q}^j g\right\rangle = \langle \mathcal{Q}_y f(y),T^y g\rangle = (\mathcal{Q} f) * g.
 		\end{align*}
 		\item Using the intertwining property of the generating function:
 		\begin{align*}
 			f *_t \phi(s,t)
 			& = \left\langle f(y), \sum_{k=0}^{\infty}  \phi_k(y)\, \mathcal{Q}^{k}_t \phi(s,t)\right\rangle_y\\
 			& = \left\langle f(y),\sum_{k=0}^{\infty}  \phi_k(y)\, \tilde{\mathcal{P}}^{k}_s \phi(s,t)\right\rangle_y&\text{[by \eqref{eq:generating-function}]}\\
 			& =  \langle f(y),\hat{\tilde{T}}^y_s  \phi(s,t)\rangle= f\, \hat{*}_s\, \phi(s,t), & \text{[by \eqref{eq:fourier-convolution}]}
 		\end{align*}
 		accordingly to the definition of the later convolution.
 		\item According to the assumptions  made in the statement:
 		\begin{align*}
 			\widehat{f*g}\,(s)
 			&= \langle(f*g)(t),\phi(s,t)\rangle_t\\
 			&= \left\langle \langle  f(y),T^y_t g(t)\rangle_y,\phi(s,t)\right\rangle_t\\
 			&= \langle f(y), \langle T^y_t g(t),\phi(s,t)\rangle_t \rangle_y\\
 			&= \langle  f(y),\langle g(t),T^y_t \phi(s,t)\rangle_t \rangle_y & \text{[by self-adjointness by $T^y_t$]}\\
 			&= \langle f(y), \langle g(t), \phi(s,y) \phi(s,t)\rangle_t\rangle_y &\text{by $\eqref{eq:generalised-binomial}$}\\
 			&= \langle f(y),\phi(s,y) \langle g(t),\phi(s,t)\rangle_t\rangle_y \\
 			&= \langle f(y),\phi(s,y)\rangle_y  \,\langle g(t),\phi(s,t)\rangle_t  = \hat{f}(s) \cdot \hat{g}(s).
 		\end{align*}
 	\end{enumerate}
 \end{proof}
 
 For the archetypal generating function~\eqref{eq:generating-function-archetypal} (or, more generally, in any case when $\tilde{\mathcal{P}}$ is a multiplication operator) the convolution on the right-hand side of ~\eqref{eq:generating-intertwining} reduces to a multiplication operator, see  \eqref{eq:convolution-fourier}.
 
 The familiar structure of~\eqref{eq:convolution-fourier} can also be made completely explicit. Let 
 $(\tilde{\texttt{E}},\{\tilde{p}_n\}_0^\infty, \tilde{\mathcal{Q}}, \tilde{\mathcal{P}}, \tilde{\ell}_0)$ be the archetypal umbral scheme represented on Remark~\ref{ex:archetypal-polinom} and let $(\texttt{E},\{p_n\}_0^\infty,\mathcal{Q}, \mathcal{P}, \ell_0)$ be its slight modification:
 \begin{displaymath}
 	{p}_n= \frac{({\rm i} t)^n}{n!}, \qquad {\mathcal{Q}} = \frac{1}{{\rm i}} \frac{{\rm d}\,}{{\rm d} t}, \qquad {\mathcal{P}} = {\rm i} t I, \qquad \langle\tilde{\ell}_0,f\rangle = f(0).
 \end{displaymath}
 Then the generating function~\eqref{eq:generating-function} is the exponent
 \begin{displaymath}
 	\phi(s,t) = \sum_{k=0}^\infty k! \, \tilde{p}_k(s) \, p_k(t)
 	= \sum_{k=0}^\infty k!\, \frac{t^k}{k!}  \frac{({\rm i} s)^k}{k!} 
 	= \sum_{k=0}^\infty \frac{({\rm i} st)^k}{k!} = {\rm e}^{{\rm i} st}.
 \end{displaymath}
 A pairing $\langle\cdot,\cdot\rangle_a$ which makes $\mathcal{Q}$ self-adjoin is the averaging over the real line and the respective transform~\eqref{eq:fourier-speacial} becomes the usual Fourier transform:
 \begin{displaymath}
 	f(t)\mapsto \hat{f}(s)= \langle f(\cdot),\phi(s,\cdot)\rangle_a = \int\limits_{-\infty}^\infty f(t)\, {\rm e}^{-{\rm i} st}\,{\rm d} t.
 \end{displaymath}
 The generalised translation and convolution in this case are usual translation and convolutions on the real line.
 Thereafter, the formula $(f*g)\,\hat{}= \hat{f} \cdot \hat{g}$~\eqref{eq:convolution-fourier} turns to be the classical property of convolutions.

\section{Semigroup analysis for the Bessel operator}

\subsection{Singular diffusion equation}

Singular diffusion equation is $\frac{1}{2}(B_\gamma)_x u=\partial_t u$, where $B_\gamma$ is the Bessel operator \eqref{Bess0}.

We define the {\it singular heat kernel} as the function
\begin{equation*}
	E^\gamma_t(x) = \frac{2^{\frac{1-\gamma}{2}}}{  \Gamma\left(\frac{\gamma + 1}{2}\right)}t^{-\frac{\gamma+1}{2}} e^{-\frac{x^2}{2t}},\qquad t > 0.
\end{equation*}
For $t<0$ we put $E^\gamma_t(x)=0$. At $t=0$ the initial kernel is understood in the distributional sense specified below.

Let us give some properties of $E^\gamma_t(x)$.

\begin{enumerate}
	\item Since $e^{-\frac{x^2}{2t}}\le 1$,
	$$
	0<E_t^\gamma(x)\le \frac{A_\gamma}{t^{\frac{1+\gamma}{2}}},
	\qquad
	A_\gamma=\frac{2^{\frac{1-\gamma}{2}}}{\Gamma\left(\frac{\gamma+1}{2}\right)}.
	$$
	The strict positivity holds for $x>0$, $t>0$.
	\item	The kernel $E^\gamma_t(x)$ is smooth for $x,t>0$.
	Every derivative has the form
	$$
	\partial_t^m\partial_x^k E_t^\gamma(x)
	=
	t^{-\frac{1+\gamma+k}{2}-m}
	P_{m,k}\!\left(\frac{x}{\sqrt{t}}\right)
	e^{-\frac{x^2}{2t}},
	$$
	with $P_{m,k}$ a polynomial. For $x>0$ and $t>\delta>0$
	all derivatives of $E^\gamma_t(x)$ of all orders are uniformly bounded.
	\item $E^\gamma_t \in L^\gamma_p$ for every $p \in [1, +\infty]$ and  has the averaging property:
	\begin{equation}\label{Usr}
		||E^\gamma_t||_{1,\gamma}=	\int\limits_0^\infty E^\gamma_t(x) x^\gamma dx = 1.
	\end{equation}
	\item The function $\psi(x,t)=E^\gamma_t(x)$ is singular in $(0, 0)$ and solves in the distributional sense $S_{\mathrm{ev}}'$ the Cauchy problem
	$$
	\begin{cases}
		\frac{1}{2}(B_\gamma)_x \psi=\partial_t \psi, & x>0,\ t > 0; \\[4pt]
		\psi(x,0)= \delta_\gamma, & x>0.
	\end{cases}
	$$
	Indeed, the substitution
	$x=\sqrt{t}\,r$ gives
$$
	\int\limits_0^\infty E_t^\gamma(x)\varphi(x)x^\gamma\,dx
	=\int\limits_0^\infty E_1^\gamma(r)\varphi(\sqrt{t}\,r)r^\gamma\,dr
	\longrightarrow \varphi(0),\quad \text{as}\quad t\to 0,\quad \varphi\in S_{\mathrm{ev}}.
$$
	The limit follows by dominated convergence and~\eqref{Usr}.
	\item Hankel transform by $x$ is 
	\begin{equation}\label{Ht}
		(H_\gamma)_x[E^\gamma_t(x)](\xi)=\int\limits_{0}^{\infty} {j}_{\frac{\gamma-1}{2}} (x\xi)\,
		E^\gamma_t(x)x^\gamma\,dx= e^{-\frac{t\xi^2}{2}}.
	\end{equation}
\end{enumerate}

\begin{definition}
	For $t>0$, the generalized convolution~\eqref{svertka} operator
	\begin{equation}\label{PGC}
		(G^\gamma_t f)(x) =(E^\gamma_t* f)_\gamma= \frac{t^{-\frac{\gamma+1}{2}}}{2^{\frac{\gamma-1}{2}}  \Gamma\left(\frac{\gamma + 1}{2}\right)}\int\limits_0^\infty e^{-\frac{y^2}{2t}}\,^\gamma {T}^yf(x) \,y^\gamma dy, \qquad f\in L^\gamma_p(\mathbb{R}_+),
	\end{equation}
	is called the \textit{singular diffusion semigroup} $\{G^\gamma_t\}_{t \geq 0}$. The family at $t=0$ is $G_0^\gamma=I$.
\end{definition}

Interestingly, the semigroup $G^\gamma_t$ implements the exponentiation~\eqref{eq:typical-semigroup} of the Bessel operator through the generalised translation as shown in the next statement. 
\begin{proposition}
	The umbral representation of the singular diffusion semigroup for even polynomials is
	$$
	(G^\gamma_t f)(x)
	=
	\sum_{n=0}^{\infty}
	\frac{(t/2)^n}{n!}B_\gamma^n f(x)
	=
	e^{\,\frac{t}{2}B_\gamma}f(x),\qquad B_{\gamma}=\frac{d^2}{d x^2}+\frac{\gamma}{x}\frac{d}{d x}.
	$$
\end{proposition}	
\begin{proof}
	This representation is obtained by substituting the expansion of the generalized translation \eqref{generalisedtranslation} into \eqref {PGC} and then evaluating the  integral.
	We obtain
	$$(G^\gamma_t f)(x)
	=
	\frac{t^{-\frac{1+\gamma}{2}}}
	{2^{\frac{\gamma-1}{2}}\Gamma\!\left(\frac{\gamma+1}{2}\right)}
	\sum_{n=0}^{\infty}
	\frac{\Gamma\!\left(\frac{\gamma+1}{2}\right)}
	{4^n n!\,\Gamma\!\left(n+\frac{\gamma+1}{2}\right)}
	B_\gamma^n f(x)
	\int\limits_0^\infty
	e^{-\frac{y^2}{2t}}
	y^{2n+\gamma}\,dy.$$
	The  integral is (see formula 3.461.2, p.~337 in \cite{GR})
	$$
	\int\limits_0^\infty
	e^{-\frac{y^2}{2t}}
	y^{2n+\gamma}\,dy
	=
	2^{\,n+\frac{\gamma-1}{2}}
	t^{\,n+\frac{\gamma+1}{2}}
	\Gamma\!\left(n+\frac{\gamma+1}{2}\right).
	$$
	Calculating coefficients,
	we get 
	that the singular diffusion semigroup is exactly the operator exponential $e^{\frac{t}{2}B_\gamma}$:
	$$
	(G^\gamma_t f)(x)
	=
	\sum_{n=0}^{\infty}
	\frac{t^n}{2^n n!}
	B_\gamma^n f(x)
	=
	e^{t\cdot\frac{1}{2}B_\gamma}f(x).
	$$
\end{proof}

Since the Bessel functions $j_{\frac{\gamma-1}{2}}(\lambda\,y)$ implements the generating function~\eqref{eq:generating-function} for the operator $\tilde{\mathcal{P}} = xI$ of multiplication,  the intertwining property~\eqref{eq:generating-intertwining} reads as follows.
\begin{proposition}
	\label{pr:conv-2-mult}
	The operator $G_t^\gamma$  acts on a normalized Bessel function as multiplication by an exponential:
	\begin{equation}\label{expM}
		(G_t^\gamma\, j_{\frac{\gamma-1}{2}}(\lambda\,y))(x)=e^{-\lambda^{2}\frac{t}{2}}\,j_{\frac{\gamma-1}{2}}(\lambda x).
	\end{equation}
\end{proposition}
\begin{proof}
	Applying the product formula \eqref{product}
	we get
	$$
	\bigl(G_t^\gamma j_{\frac{\gamma-1}{2}}(\lambda\,y)\bigr)(x)
	=
	j_{\frac{\gamma-1}{2}}(\lambda x)
	\int\limits_0^\infty
	E^\gamma_t(y)\,
	j_{\frac{\gamma-1}{2}}(\lambda y) y^\gamma\,dy.
	$$
	
	Using the definition \eqref{FBess1}
	and formula   2.12.3.1 on p. 175 in \cite{IR2} 
	$$
	\int\limits_0^\infty
	e^{-\alpha y^2}
	J_{\frac{\gamma-1}{2}}(\lambda y)\,
	y^{\frac{\gamma+1}{2}}\,dy
	=
	\frac{\lambda^{\frac{\gamma-1}{2}}}
	{(2\alpha)^{\frac{\gamma+1}{2}}}
	e^{-\frac{\lambda^2}{4\alpha}},
	\qquad
	\gamma>-1,\quad \alpha>0,
	$$
	with $\alpha=\frac{1}{2t}$, we obtain
	$$
	\int\limits_0^\infty
	E^\gamma_t(y)\,
	j_{\frac{\gamma-1}{2}}(\lambda y)  y^\gamma\,dy
	=
	e^{-\frac{\lambda^2 t}{2}},
	$$
	and consequently we get \eqref{expM}.
\end{proof}

\begin{proposition}
	Another representation of \eqref{PGC} is
	\begin{equation}\label{PGC03}
		(G^\gamma_t f)(x)=\int\limits_0^\infty\,^\gamma {T}^y_x[E_t^\gamma(x)]f(y) \,y^\gamma dy=\frac{t^{-\frac{\gamma+1}{2}}}{2^{\frac{\gamma-1}{2}}\Gamma\left(\frac{\gamma + 1}{2}\right)} \int\limits_0^\infty e^{-\frac{x^2+y^2}{2t}} {i}_{\frac{\gamma-1}{2}}\left(\frac{xy}{t}\right) f(y) \,y^\gamma dy,
	\end{equation}
\end{proposition}	
\begin{proof}
	Let us notice that generalized translation $^\gamma {T}^y$ is self-adjoint with weight $x^\gamma$ (see \cite{Levitan51a}), so we can rewrite \eqref{PGC} in the form
	$$	(G^\gamma_t f)(x)=\int\limits_0^\infty\,^\gamma {T}^y_x[E_t^\gamma(x)]f(y) \,y^\gamma dy=\frac{t^{-\frac{\gamma+1}{2}}}{2^{\frac{\gamma-1}{2}}  \Gamma\left(\frac{\gamma + 1}{2}\right)} \int\limits_0^\infty \,^\gamma {T}^y_x[e^{-\frac{x^2}{2t}}]f(y) \,y^\gamma dy.
	$$
	
	Using formula \eqref{Sdvog011}, we obtain
	$$
	\begin{aligned}
		{}^\gamma T^y_x e^{-\frac{x^2}{2t}}
		&=
		\frac{2^{\gamma} C(\gamma)}{(4xy)^{\gamma-1}}
		\int\limits_{|x-y|}^{x+y} z\, e^{-\frac{z^2}{2t}}
		\left[(z^2-(x-y)^2)((x+y)^2-z^2)\right]^{\frac{\gamma}{2}-1} dz
		= \{z^2 = \zeta\}= \\
		&= \frac{2^{\gamma-1} C(\gamma)}{(4xy)^{\gamma-1}} \int\limits_{(x-y)^2}^{(x+y)^2} e^{-\frac{\zeta}{2t}}
		\left[(\zeta-(x-y)^2)((x+y)^2-\zeta)\right]^{\frac{\gamma}{2}-1} d\zeta=\\
		&
		= \{\zeta - (x-y)^2 = w\}= \frac{2^{\gamma-1} C(\gamma)}{(4xy)^{\gamma-1}} e^{-\frac{(x-y)^2}{2t}}
		\int\limits_0^{4xy} e^{-\frac{w}{2 t}}
		\left[w(4xy-w)\right]^{\frac{\gamma}{2}-1} dw.
	\end{aligned}
	$$
	Applying formula 2.3.6.2 from \cite{IR1} of the form
	$$
	\int\limits_0^a x^{\alpha-1}(a-x)^{\alpha-1} e^{-px} \, dx
	= \sqrt{\pi}\,\Gamma(\alpha)
	\left(\frac{a}{p}\right)^{\alpha-\frac{1}{2}}
	e^{-\frac{ap}{2}} I_{\alpha-\frac{1}{2}}\left(\frac{ap}{2}\right),
	\qquad
	\operatorname{Re}(\alpha)> 0,
	$$
	we obtain
	$$
	\int\limits_0^{4xy} e^{-\frac{w}{2t}} \left[w(4xy-w)\right]^{\frac{\gamma}{2}-1} dw
	=
	\sqrt{\pi}\,\Gamma\!\left(\frac{\gamma}{2}\right)
	(8xyt)^{\frac{\gamma-1}{2}}e^{-\frac{xy}{t}}
	I_{\frac{\gamma-1}{2}}\!\left(\frac{xy}{t}\right),
	$$
	and, after simplifying, we get
	$$
	{}^\gamma T^y_x e^{-\frac{x^2}{2t}}= 2^{\frac{\gamma-1}{2}}\Gamma\!\left(\frac{\gamma+1}{2}\right)\left(\frac{t}{xy}\right)^{\frac{\gamma-1}{2}} e^{-\frac{x^2+y^2}{2t}}
	I_{\frac{\gamma-1}{2}}\!\left(\frac{xy}{t}\right)= e^{-\frac{x^2+y^2}{2t}}
	i_{\frac{\gamma-1}{2}}\!\left(\frac{xy}{t}\right).
	$$
	Therefore,
	\begin{equation}\label{PGC04}
		\,^\gamma {T}^y_x[E_t^\gamma(x)]=\frac{t^{-\frac{\gamma+1}{2}}}{2^{\frac{\gamma-1}{2}}  \Gamma\left(\frac{\gamma + 1}{2}\right)} e^{-\frac{x^2+y^2}{2t}}
		i_{\frac{\gamma-1}{2}}\!\left(\frac{xy}{t}\right)
	\end{equation}
	that gives \eqref{PGC03}.
\end{proof}

\begin{remark}\label{print}
	The kernel $\,^\gamma {T}^y_x[E_t^\gamma(x)]$ in \eqref{PGC03} given by \eqref{PGC04} is  the transition density, with respect to $y^\gamma\,dy$, of the standard-speed Bessel process of dimension $\delta{\,=\,}\gamma{\,+\,}1$, started at $x$ (see \cite{going2003survey}). Its generator is $\tfrac12 B_\gamma$, and its density from zero is $p_t^\gamma(0,y)=E_t^\gamma(y)$.
	$$
	p^\gamma_t(x,y)=\,^\gamma {T}^y_x[E_t^\gamma(x)]=\frac{t^{-\frac{\gamma+1}{2}}}{2^{\frac{\gamma-1}{2}}  \Gamma\left(\frac{\gamma + 1}{2}\right)} e^{-\frac{x^2+y^2}{2t}}
	i_{\frac{\gamma-1}{2}}\!\left(\frac{xy}{t}\right).
	$$
\end{remark}

\begin{theorem}\label{Th01}
	Let $f{\,\in\,}L^\gamma_p$, $1{\,\leq\,}p{\,<\,}\infty$ and $u(x,t){\,=\,}(G^\gamma_t f)(x)$.
	\begin{enumerate}
		\item  The function $u(x,t){\,=\,}(G^\gamma_t f)(x){\,\in\,}C^\infty(\mathbb{R}^2_+)$, $\mathbb{R}^2_+{\,=\,}\mathbb{R}_+{\times}\mathbb{R}_+ $. This is called
	  instantaneous regularization. 
		\item The function $u(x,t){\,=\,}(G^\gamma_t f)(x)$ solves
		$$
		\begin{cases}
			\frac{1}{2}(B_\gamma)_x u=\partial_tu , & x>0,\ t > 0; \\[4pt]
			\lim\limits_{t \to +0} \|u(\cdot,t) - f(\cdot)\|_{p,\gamma} = 0.
		\end{cases}
		$$
		\item For fixed $t$	we have $u(\cdot,t) \in L^\gamma_p$, and $\|u(\cdot,t)\|_{p,\gamma} \le \|f(\cdot)\|_{p,\gamma}$.
	\end{enumerate}
\end{theorem}
\begin{proof} \begin{enumerate}
		\item The function $e^{-\frac{x^2+y^2}{2t}}\, i_{\frac{\gamma-1}{2}}\!\left(\frac{xy}{t}\right)$ in \eqref{PGC03} is infinitely differentiable  with respect to both $x$ and $t$, when $x,t>0$,  therefore $(G^\gamma_t f)(x) \in C^\infty(\mathbb{R}^2_+)$.
		
		\item Since $u{\,=\,}(G^\gamma_t f)(x){\,=\,}(E_t^\gamma*_x f)_\gamma$ is the generalized convolution \eqref{svertka} of $f$ with the fundamental solution $\psi=E_t^\gamma$ of the equation $\frac{1}{2}(B_\gamma)_x \psi{\,=\,}\partial_t \psi$, the equation $\frac{1}{2}(B_\gamma)_x u{\,=\,}\partial_tu$ holds for $t>0$.

		Now let us prove $\lim\limits_{t \to +0} \|u(\cdot,t) - f(\cdot)\|_{p,\gamma} = 0$. Taking into account \eqref{Usr} and the fact that the function $z \mapsto |z|^p$ is convex for $p \ge 1$, since 
		$E^\gamma_t(y)\, y^\gamma \, dy$ is a probability measure (see Remark \ref{print}), Jensen's inequality gives
		$$
		\int\limits_0^\infty |u(x,t) - f(x)|^px^\gamma dx
		=\int\limits_0^\infty \left| \int\limits_0^\infty E^\gamma_t(y) \left[ {}^\gamma T^y_x f(x) - f(x) \right] y^\gamma \, dy \right|^p x^\gamma dx\le
		$$
		$$
		\le\int\limits_0^\infty \left( \int\limits_0^\infty  E^\gamma_t(y) \left| {}^\gamma T^y_x f(x) - f(x) \right|^p y^\gamma \, dy\right)   x^\gamma dx=I_1+I_2,
		$$
		where for		$r=r(t) > 0$, $\sqrt{t} \ll r(t) \ll 1$, $r(t)\to+0$	as $t\to+0$
		$$
		I_1=\int\limits_0^\infty  \left( \, \int\limits_0^r  E^\gamma_t(y) \left| {}^\gamma T^y_x f(x) - f(x) \right|^p \,y^\gamma dy \right)  \, x^\gamma dx,
		$$
		$$
		I_2=\int\limits_0^\infty  \left( \, \int\limits_r^\infty  E^\gamma_t(y) \left| {}^\gamma T^y_x f(x) - f(x) \right|^p \,y^\gamma dy \right)  \, x^\gamma dx.
		$$

		Let us estimate the first integral $I_1$. Swapping the order of integration in $I_1$ gives:
		$$
		I_1=\int\limits_0^r E^\gamma_t(y) \left( \int\limits_0^\infty \left| {}^\gamma T^y_x f(x) - f(x) \right|^p x^\gamma \, dx \right) y^\gamma \, dy
		= \int\limits_0^r E^\gamma_t(y) \left\| {}^\gamma T^y f - f \right\|_{p,\gamma}^p y^\gamma \, dy.
		$$
		For $y \in (0,r)$ we have
		$$
		\left\| {}^\gamma T^y f - f \right\|_{p,\gamma}^p \le \sup_{0 < h \le r} \left\| {}^\gamma T^h f - f \right\|_{p,\gamma}^p = [\omega_r^\gamma(f)]^p,
		$$
		where $\omega_r^\gamma(f)$ is the modulus of continuity of the generalized translation \eqref{MTr}.
		Therefore,
		$$
		I_1 \le [\omega_r^\gamma(f)]^p \int\limits_0^r E^\gamma_t(y) \, y^\gamma \, dy \le [\omega_r^\gamma(f)]^p \int\limits_0^\infty E^\gamma_t(y) \, y^\gamma \, dy = [\omega_r^\gamma(f)]^p,
		$$
		since \eqref{Usr}. Hence,
		$
		I_1 \le [\omega_r^\gamma(f)]^p \to 0$ as $t \to +0$.

		As for the second integral $I_2$, using
		the estimates $\|{}^\gamma T^y f\|_{p,\gamma} \le \|f\|_{p,\gamma}$ and
		$$
		[\omega_r^\gamma(f)]^p \le \left( \|{}^\gamma T^y f\|_{p,\gamma} + \|f\|_{p,\gamma} \right)^p \le 2^p \|f\|_{p,\gamma}^p,
		$$
		we get
		$$
		I_2= 2^p \|f\|_{p,\gamma}^p \int\limits_r^\infty E^\gamma_t(y)\, y^\gamma \, dy= \frac{2^{p-\frac{\gamma-1}{2}} \|f\|_{p,\gamma}^p}{\Gamma\left(\frac{\gamma + 1}{2}\right)}\,t^{-\frac{\gamma+1}{2}}\int\limits_r^\infty e^{-\frac{y^2}{2t}} \, y^\gamma \, dy.
		$$
		Now, substitution   $y = u\sqrt{t}$ gives
		$$
		I_2=\frac{2^{p-\frac{\gamma-1}{2}} \|f\|_{p,\gamma}^p}{\Gamma\left(\frac{\gamma + 1}{2}\right)}\int\limits_{r/\sqrt{t}}^\infty e^{-\frac{u^2}{2}} \, u^\gamma \, du\to 0,\qquad \text{as }\qquad t \to +0.
		$$
		
		\item Applying  the integral Minkowski inequality, $L^\gamma_p$-boundedness of the generalized translation and \eqref{Usr}, we obtain
		$$
		\|u(x,t)\|_{p,\gamma}
		= \left\|   \int\limits_0^\infty E^\gamma_t(y) \, ({}^\gamma T^y f)(x)\, y^\gamma \, dy \right\|_{p,\gamma}\le
		$$
		$$
		\le  \int\limits_0^\infty E^\gamma_t(y) \, \left\| {}^\gamma T^y f \right\|_{p,\gamma} \, y^\gamma \, dy\le \left\|   f \right\|_{p,\gamma}\int\limits_0^\infty  E^\gamma_t(y) \, y^\gamma \, dy=\left\|   f \right\|_{p,\gamma}.
		$$
		In particular, since $\|f\|_{p,\gamma}{\,<\,}\infty$ for $f{\,\in\,}L^\gamma_p$, we also get $u(\cdot,t){\,\in\,}L^\gamma_p$ for every fixed $t{\,>\,}0$.
	\end{enumerate}
\end{proof}

\subsection{Singular diffusion semigroup}

In this subsection we prove that the singular diffusion semigroup $G^\gamma_t$ is a strongly continuous semigroup on $L^\gamma_p$ generated by the closure of operator $\frac{1}{2}B_\gamma$, whose coefficient $\frac{\gamma}{x}$ has a singularity.

Let $X$ be a complex Banach space with norm $\|\cdot\|$.
By $\mathcal{L}(X)$ we denote the Banach algebra of all bounded linear operators on $X$, equipped with the operator norm, which is again denoted by $\|\cdot\|$.

A family $\{T_t\}_{t\geq 0}$ of bounded linear operators on a Banach space $X$ is called a {\it one-parameter semigroup} on $X$ if $T(\cdot):\mathbb{R}_+\to \mathcal{L}(X)$ satisfies the functional equation $T_{t+s}=T_tT_s$ (for all $t,s \geq 0$) and the initial condition $T_0=I$.

A semigroup $\{T_t\}_{t\geq 0}$ is called a semigroup of type $C_0$, or a strongly continuous semigroup, if the following condition holds:
$
\lim\limits_{t\to +0}\|T_{t}\varphi -\varphi \|=0
$
for every fixed element $\varphi \in X$.
A strongly continuous semigroup is called a contraction semigroup if the following condition holds:
$
\|T_{t}\|\leq 1.
$

Let $\{T_t\}_{t\geq 0}$ be a semigroup of type $C_0$. Its generator (or infinitesimal generator) $A$ is defined by the equality
$$
Af=\lim_{t\to 0+}\frac{T_tf-f}{t}.
$$
A function $f$ lies in the domain of the operator $A$ if and only if this limit exists. Thereafter, the semigroup can be recovered from the generator $A\in\mathcal{L}(X)$ by the exponentiation~\eqref{eq:typical-semigroup}.

\begin{theorem}\label{thm:main}
	The singular diffusion semigroup $\{G^\gamma_t\}_{t\ge 0}$~\eqref{PGC}  is a $C_0$-semigroup of contractions  on
	$L^\gamma_p$, $1{\,\le\,}p{\,<\,}\infty$, and its generator $A$ is the closure of  $\frac{1}{2}B_\gamma$ initially defined on the
	even Schwartz functions $S_{{\rm ev}}$,  which form a core for $A$ (the even extension encoding the reflecting boundary condition at $x=0$).
\end{theorem}
\begin{proof}
	In order to prove  that the family $\{G^\gamma_t\}_{t \ge 0}$ defined by \eqref{PGC} is a one-parameter semigroup of bounded linear operators on $L^\gamma_p$, $1{\,\le\,}p{\,<\,}\infty$ we need to show linearity
	boundedness and semigroup property. Linearity $G^\gamma_t(\alpha f{+}\beta g){\,=\,}\alpha G^\gamma_t f{+}\beta G^\gamma_t g$ is clear. 
	The boundedness of $G^\gamma_t$, namely
	$\|G^\gamma_t\|_{p,\gamma}\le \|f\|_{p,\gamma}$,
	established in Theorem \ref{Th01}, shows that $G^\gamma_t$ is a contraction.
	In order to prove semigroup property, let us apply the Hankel transform to $(G^\gamma_t f)(x)$ in the variable $x$, using \eqref{Ht}, we obtain
	\begin{multline*}
		(H_\gamma)_x[(G^\gamma_tf)(x)](\xi,t)
		=(H_\gamma)_x[(E^\gamma_t*f)_\gamma](\xi,t)=\\
		=(H_\gamma)_x[E^\gamma_t(x)](\xi)\,
		(H_\gamma f)(\xi)=e^{-\frac{t\xi^2}{2}}(H_\gamma f)(\xi).
	\end{multline*}
	Next, applying the Hankel transform to $G^\gamma_t E^\gamma_s(x)$ in the variable $x$ we get
	\begin{multline*}
		(H_\gamma)_x G^\gamma_tE^\gamma_s(x)=(H_\gamma)_x\int\limits_0^\infty E^\gamma_s(y)
		{}^\gamma T_x^y E^\gamma_t(x) \,y^\gamma\,dy=\\
		=
		(H_\gamma)_x[E^\gamma_t(x)](\xi)\,
		(H_\gamma)_x[E^\gamma_s(x)](\xi)=e^{-\frac{t\xi^2}{2}}e^{-\frac{s\xi^2}{2}}
		=e^{-(t+s)\frac{\xi^2}{2}}.
	\end{multline*}
	Consequently,
	\begin{multline*}
		G^\gamma_t E^\gamma_s(x)
		=(E^\gamma_t(x)*E^\gamma_s(x))_\gamma
		=\int\limits_0^\infty E^\gamma_s(y)\,{}^\gamma {T}_x^y E^\gamma_t(x)\,y^\gamma\,dy=\\
		=(H_\gamma)_\xi^{-1}e^{-(t+s)\frac{\xi^2}{2}}
		=E^\gamma_{t+s}(x).
	\end{multline*}
	
	Therefore, by the above and the associativity of the generalized convolution, we obtain
	\begin{multline*}
		(G^\gamma_t(G^\gamma_s f)(y))(x)
		=\bigl(E^\gamma_t(x)*(E^\gamma_s(y)*f(y))_\gamma(x)\bigr)_\gamma=\\
		=\bigl((E^\gamma_t(y)*E^\gamma_s(y))_\gamma(x)*f(x)\bigr)_\gamma
		=\bigl(E^\gamma_{t+s}(x)*f(x)\bigr)_\gamma
		=(G^\gamma_{t+s}f)(x),
	\end{multline*}
	which proves the semigroup property.

	Since $(G^\gamma_tf)(x)$ tends to $f(x)$ uniformly on every compact
	subset of $\mathbb{R}_+$ as $t{\to}{+}0$,
	$(G^\gamma_t f)(x)\rightrightarrows f(x)$, $ t{\to}{+}0,$
	we have $G^\gamma_0=I$, where $I$ is the identity operator.

	Strong continuity  and contraction property of $G^\gamma_t$,  i.e.
	$$
	\lim_{t \to +0} \|G^\gamma_t f - f\|_{p,\gamma} = 0 \qquad \text{for all }\qquad  f \in L^\gamma_p
	$$
	and
	$
	\|G^\gamma_t\| \le 1
	$
	were shown in Theorem \ref{Th01}.

	Finally, direct computations show that the derivative of $e^{-\frac{t\xi^2}{2}}$ with
	respect to $t$ at $t=0$ is the multiplication operator
	$$
	\lim_{t\to +0}\frac{e^{-\frac{t\xi^2}{2}}f(\xi)-f(\xi)}{t}
	=-\frac{\xi^2}{2}f(\xi),\qquad f\in S_{{\rm ev}}.
	$$
	
	Since the Hankel transform applied to the Bessel  operator  has the form \eqref{HanTrB},
	the inverse Hankel transform of the multiplication operator $\left(-\frac{\xi^2}{2}\right)$ is the
	Bessel operator $\frac{1}{2}B_\gamma$ in $ L_2^\gamma$. 
	
	Since, by \eqref{HanTrB}, the Hankel transform $\mathcal H_\gamma$ intertwines the Bessel operator with multiplication by $\left(-\frac{\xi^2}{2}\right)$,
	$$
	\mathcal H_\gamma\!\left[\tfrac12 B_\gamma f\right](\xi)=-\frac{\xi^2}{2}\,\mathcal H_\gamma[f](\xi),
	$$
	the conjugated operator $\mathcal H_\gamma^{-1}\left(-\frac{\xi^2}{2}\right)\,\mathcal H_\gamma$ coincides with $\frac{1}{2} B_\gamma$ on a dense domain (and hence, by closure, as a self-adjoint operator on $L^\gamma_2(\mathbb{R}_+)$).
	
	It remains to identify the generator on $L_p^\gamma$ for all $1\le p<\infty$. For $f\in S_{\mathrm{ev}}$, the expansion
$$
	G_t^\gamma f=\sum_{n\ge0}\frac{(t/2)^n}{n!}B_\gamma^n f
$$
 gives
$$
	\left\|\frac{G_t^\gamma f-f}{t}-\tfrac12B_\gamma f\right\|_{p,\gamma}=O(t)\to0,
$$
	so $\tfrac12B_\gamma f=Af$ for $f\in S_{\mathrm{ev}}$, where $A$ is the generator. Since $S_{\mathrm{ev}}$ is dense in $L_p^\gamma$ and $G_t^\gamma$-invariant, it is a core for $A$, hence $A$ is the closure of $\tfrac12B_\gamma$ initially defined on $S_{\mathrm{ev}}$.  This completes the proof. 
\end{proof}	

\begin{remark}\label{HeatEv}
For integer dimension $d=\gamma+1$, in the spherically symmetric case, the radial part of the $d$-dimensional Laplacian reduces to a Bessel-type operator $B_\gamma$. Consequently, the singular diffusion semigroup $G_t^\gamma=e^{tB_\gamma/2}$ maps an initial temperature distribution $u(x,0)$ to the temperature distribution $u(x,t)$ at time $t\ge 0$. Thus $G_t^\gamma$ governs the evolution of the temperature distribution in the spherically symmetric case.
\end{remark}

\begin{theorem}[Three representations of the Bessel heat semigroup]
	\label{thm:three-bessel-representations}
	Let $\gamma{\,>\,}0$ and let $p_n$ be the umbral basis defined in \eqref{eq:bessel-umbral-sequence}. Then, for $t{\,>\,}0$, the following three representations of 	the singular diffusion semigroup $G_t^\gamma $ are valid.
	\begin{enumerate}
		\item \textbf{Umbral representation.} Let $f{\,=\,}\sum\limits_{n=0}^{N} a_n\, p_n$, $a_n{\,\in\,}\mathbb{R}$, $N{\,<\,}\infty$,  $g_f{\,=\,}\tfrac12[B_\gamma^2,\mathcal P]f$,
		where $\mathcal P p_n{\,=\,}(n+1)p_{n+1}$. Then
	$$
		G_t^\gamma f=
		\sum_{k\geq 0}\left(
		\frac{(t/2)^{2k}}{(2k)!}\,B_\gamma^{2k} f
		+\frac{(t/2)^{2k+1}}{(2k+1)!}\,B_\gamma^{2k} g_f
		\right).
	$$
		The sum is finite. In the notation of \eqref{eq:H-representation},
		it is the action of $\rho_{\texttt{E}}(0,0,-t/2)$ on even polynomials.
		
		\item \textbf{Hankel representation.} The integral operator extends
		to a bounded operator on $L_2^\gamma$. With the Hankel transform
		$H_\gamma$ of \eqref{HanTr},
		\[
		H_\gamma(G_t^\gamma f)(\xi)
		=e^{-t\xi^2/2}(H_\gamma f)(\xi)
		\qquad\text{for almost every }\xi>0.
		\]
		
		\item \textbf{Probabilistic representation.} If $X$ is the
		conservative Bessel process of dimension $(\gamma+1)$ started at $x$, then
	$$
		(G_t^\gamma f)(x)=\mathbb E_x[f(X_t)]=\int\limits_0^\infty f(y)\,p_t^\gamma(x,y)\,y^\gamma\,\mathrm{d}y
	$$
		for bounded Borel functions and even polynomials. In particular,
		$\mu_t(\mathrm{d}y){\,=\,}E_t^\gamma(y)y^\gamma\,\mathrm{d}y$ is the law of $X_t$ started at zero.
	\end{enumerate}
\end{theorem}
\begin{proof}
	\textit{Umbral representation.}
	The agreement of the finite binomial formula~\eqref{eq:generalised-binomial}
	with the angular integral~\eqref{Tr} gives
	$$
	({}^\gamma T^r p_n)(x)=\sum_{m=0}^n p_m(r)p_{n-m}(x).
$$
	The variable $z=r^2/(2t)$ under $\mu_t$
	has density $z^{\frac{\gamma-1}{2}}e^{-z}/\Gamma\left(\frac{\gamma+1}{2}\right)$. Using its moments in
	\eqref{eq:bessel-umbral-sequence} gives
	$\int p_m(r)\,\mu_t(\mathrm{d}r)=(t/2)^m/m!$. Averaging yields
	$$
	G_t^\gamma p_n=\sum_{m=0}^n\frac{(t/2)^m}{m!}\,p_{n-m}.
$$
	With $p_j{\,=\,}0$ for $j{\,<\,}0$, the ladder rules \eqref{eq:hat-Q} and
	\eqref{eq:hat-P} give $B_\gamma^2 p_n{\,=\,}p_{n-2}$ and $g_{p_n}{\,=\,}p_{n-1}$.
	Grouping the terms by the parity of $m$ and using linearity gives
	the stated even-power formula. Equations \eqref{eq:exp-hat-P}
	and \eqref{eq:H-representation} identify the same finite sum with
	the action of $\rho_{\texttt{E}}(0,0,-t/2)$.
	
	\textit{Hankel representation.}
	The kernel in \eqref{PGC03}--\eqref{PGC04} is symmetric and has
	unit mass by \eqref{Tr} and \eqref{Usr}. Jensen's inequality and
	symmetry give contractivity on $L_2^\gamma$. For
	$f\in L_1^\gamma\cap L_2^\gamma$, symmetry and Fubini's theorem
	allow us to apply $G_t^\gamma$ to the bounded function
	$j_{\frac{\gamma-1}{2}}(\xi\,\cdot)$ in the Hankel integral. Equation \eqref{expM}
	then gives the multiplier, and Hankel Plancherel extends the
	identity to all of $L_2^\gamma$.
	
	\textit{Probabilistic representation.}
	Equation \eqref{PGC03} identifies the angular average with the
	kernel integral on continuous compactly supported functions.
	Remark~\ref{print} identifies the kernel measure as the Bessel
	transition law, including $\mu_t$ when the process starts at zero.
	Equality of these measures gives the formula for bounded Borel
	functions. The angular radius is at most $(x+r)$, and $\mu_t$ has
	finite moments of every order, so the formula also holds for
	even polynomials.
\end{proof}

\subsection{Forward heat polynomials and backward Laguerre martingales}	

When we deal with infinite-dimensional Hilbert space of functions it is desirable to have an orthonormal basis which provides a connection of this Hilbert space  with the space of weighted squared-integrable sequences. This section is concerned with orthonormal systems of polynomials that are associated with the Bessel operator. Polynomial solutions are important in the development of numerical techniques.

Consider the Cauchy problem for the singular heat equation with initial data  $u(x,0){\,=\,}x^{2n}$, $n{\,\in\,}\mathbb{N}{\cup}\{0\}$, $x>0$, $t>0$:
$$
\left\{ \begin{array}{l}
	\frac{1}{2}(B_\gamma)_{x}u=\partial_t u,\qquad u=u(x,t)\\
	u(x,0)=x^{2n}.
\end{array} \right.
$$

Using \eqref{PGC03} and taking into account formula 2.15.5.4 in \cite{IR2}, 
we get for $t>0$
\begin{multline*}
	u(x,t)=\frac{t^{-\frac{\gamma+1}{2}}}{2^{\frac{\gamma-1}{2}}\Gamma\left(\frac{\gamma + 1}{2}\right)} \int\limits_0^\infty e^{-\frac{x^2+y^2}{2t}} {i}_{\frac{\gamma-1}{2}}\left(\frac{xy}{t}\right)   \,y^{2n+\gamma} dy=\\
	=\frac{1}{tx^{\frac{\gamma -1}{2}}}e^{-\frac{x^2}{2t}} 
	\int\limits_{0}^\infty e^{-\frac{y^2}{2t}}I_{\frac{\gamma -1}{2}}\left(\frac{x
		y}{t}\right) y^{2n+\frac{\gamma+1}{2}} dy=\\
	=\frac{1}{tx^{\frac{\gamma -1}{2}}}e^{-\frac{x^2}{2t}}\frac{n!\left(\frac{x}{t}\right)^{\frac{\gamma-1}{2}}}{2^{\frac{\gamma+1}{2}}\left(\frac{1}{2t} \right)^{n+\frac{\gamma+1}{2}} }e^{\frac{x^2}{2t}}L_n^{\frac{\gamma-1}{2}}\left(-\frac{x^2}{2t} \right) 
	=2^{n}n!t^{n}L_n^{\frac{\gamma-1}{2}}\left(-\frac{x^2}{2t} \right),
\end{multline*}
where $L_n^\alpha(z)$ is   generalized Laguerre polynomial defined 
by confluent hypergeometric functions and Kummer's transformation  
$$
L_{n}^{\alpha}(z):={n+\alpha \choose n}M(-n,\alpha +1,z),
$$
${n+\alpha \choose n}$ is a generalized binomial coefficient. 
Kummer's function of the first kind $M$ is a generalized hypergeometric series:
$$
M(a,b,z)=\sum _{{n=0}}^{\infty }{\frac {a^{{(n)}}z^{n}}{b^{{(n)}}n!}}={}_{1}F_{1}(a;b;z),
$$
where
$ a^{(0)}=1$, $a^{{(n)}}=a(a+1)(a+2)\cdots (a+n-1)\,,
$
is the rising factorial.
Another form for these generalized Laguerre polynomials of degree $n$ is
$$
L_{n}^{\alpha}(x)=\sum _{i=0}^{n}(-1)^{i}{n+\alpha \choose n-i}{\frac {x^{i}}{i!}}.
$$

Therefore, polynomial solution of the singular heat equation $\frac{1}{2}(B_\gamma)_{x}u=\partial_t u$ is
\begin{equation}\label{PolS}
	u(x,t)=2^{n}n!t^{n}L_n^{\frac{\gamma-1}{2}}\left(-\frac{x^2}{2t} \right).
\end{equation}

The generalized Laguerre polynomials $L_{n}^{\alpha}$ are orthogonal over $[0,\infty)$ with respect to the measure with weight function 
$x^{\alpha}e^{-x}$:
$$
\int\limits_{0}^{\infty }x^{\alpha }e^{-x}L_{n}^{\alpha}(x)L_{m}^{\alpha}(x)dx={\frac {\Gamma (n+\alpha +1)}{n!}}\delta _{n,m},
$$
$\delta _{n,m}$ is the  Kronecker symbol.
Therefore, by linearity and using the polynomial solution \eqref{PolS},
we find that if
$f(x){\,=\,}\sum\limits_{n=0}^\infty a_nx^{2n}$, $a_n{\,\in\,}\mathbb{R}$,
then a formal solution of the Cauchy problem
$
\tfrac12(B_\gamma)_x u{\,=\,}\partial_t u$,
$u(x,0){\,=\,}f(x)$,
is given by
$$
u(x,t)=\sum_{n=0}^{\infty}a_n\,2^{n}n!\,t^n
L_n^{\frac{\gamma-1}{2}}\!\left(-\frac{x^2}{2t}\right).
$$
It will be a solution if the series converges and termwise differentiation is justified.

\section{Probabilistic definitions in Bessel setting}

\subsection{Radially symmetric distributed random variable}

Suppose we have $N$-dimensional random vectors $\{\mathbf{r}^j\}$, where 
$\mathbf{r}^j = (r^j_1, \dots, r^j_N)$, $N{\,\geq\,}2$, whose endpoints are uniformly distributed 
on an $N$-dimensional sphere centered at the origin.
Their joint law is invariant under
simultaneous rotations, so  their sum
$
\mathbf{R}{\,=\,} \sum\limits_{j=1}^n \mathbf{r}^j
$
has a radially symmetric distribution; that is, its probability density function 
depends only on $R = |\mathbf{R}|$.  
If the vectors $\{\mathbf{r}^j\}$ are independent and identically distributed, 
this probability density function can be conveniently derived using the characteristic function.  

The characteristic function of the random vector $\mathbf{r}^j$ is given by the Fourier transform of the  probability density function $f_{\mathbf{r}_j}$:
$$
\varphi_{\mathbf{r}^j}(\boldsymbol{\xi})
= \mathbb{E}\!\left[ e^{i \langle \boldsymbol{\xi}, \mathbf{r}^j \rangle} \right]
= \int\limits_{\mathbb{R}^N} e^{i \langle \boldsymbol{\xi}, \boldsymbol{\rho} \rangle}
f_{\mathbf{r}_j}(|\boldsymbol{\rho}|) \, d\boldsymbol{\rho},
$$
where
$
\boldsymbol{\xi} = (\xi_1, \dots, \xi_N)$, $\boldsymbol{\rho} = (\rho_1, \dots, \rho_N)$, $
\langle \boldsymbol{\xi}, \boldsymbol{\rho} \rangle
= \sum\limits_{i=1}^N \xi_i \rho_i.
$

In \cite[p.155, Theorem 3.3]{SteinWeiss} the next
result is given. Suppose $g$ is a radial function in $L^1(\mathbb{R}^N)$, $N\geq 2$; thus,
$g(x) = g_0(|x|)$ for a.e. $x \in \mathbb{R}^N$. Then the Fourier transform $\hat{g}$ is also radial and
has the form $\hat{g}(x) =\hat{g}_0(|x|)$ for all $x \in \mathbb{R}^N$, where
\begin{equation}\label{FtH}
	\hat{g}_0(|x|)  
	= \frac{2\pi}{|x|^{\frac{N}{2}-1}}
	\int\limits_0^\infty g_0(s) \, J_{\frac{N}{2}-1}(2\pi |x| s) \, s^{\frac{N}{2}}\,ds.
\end{equation}

Using \eqref{FtH} we can write the characteristic function $\varphi_{\mathbf{r}^j}$ in the form
\begin{equation}\label{FtHPhi}
	\varphi_{\mathbf{r}^j}(p)=\frac{2\pi}{p^{\frac{N}{2}-1}}\int\limits_0^\infty f_{\mathbf{r}^j}(s) \, J_{\frac{N}{2}-1}(2\pi p s) \, s^{\frac{N}{2}}\,ds,\qquad p=|\boldsymbol{\xi}|.
\end{equation}
Formula \eqref{FtHPhi} is the  Hankel transform and here is not necessary to consider natural $N$. The interpretation of the case when in this situation $N$ is not natural is given in \cite{Kuznetsov}.

Let $X$ be radially symmetric distributed random variable.
Taking into account \eqref{FtHPhi}, the characteristic function of a  radially symmetric distributed random variable takes a form, cf.~\eqref{HanTr}
$$
\mathbb{E}_\gamma[{j}_{\frac{\gamma-1}{2}} (\xi X)]=(H_\gamma f)(\xi)=\int\limits_{0}^{\infty} {j}_{\frac{\gamma-1}{2}} (x\xi)\,
f(x)\,x^\gamma dx,
$$
where $f(x)$ is the probability density function 
depending only on one variable and $\mathbb{E}_\gamma$ is the weighted expectation of $\mathbf{R}$ is then given by the integral with power weight $x^\gamma$:
$$
\mathbb{E}_\gamma[X]=\langle x,f \rangle_\gamma=\int\limits_{0}^{\infty} x\cdot
f(x)\, x^\gamma dx.
$$

Generally, the $k$-th moment of a  radially symmetric distributed  random variable $X$ is defined as
$$
\mathbb{E}_\gamma[X^k]=\langle x^k,f \rangle_\gamma=\int\limits_{0}^{\infty} x^k\cdot
f(x)\, x^\gamma dx.
$$

One of the main properties of a characteristic function is connected with the sums of independent variables. If $X$ and $Y$ are independent random variables, the characteristic function of their sum is the product of their individual characteristic functions. In our case instead of regular sum we should consider the generalized addition $\oplus$ (see Theorem \ref{T01}).

\subsection{Transition density and the Chapman--Kolmogorov equation}
The generalized translation $\,^\gamma T^y$ \eqref{Tr} averages a function over the possible lengths obtained by combining two radii with a random angle. Iterating this probability kernel defines a radial random walk. The question is whether small steps, taken increasingly often,  give rise to a continuous process with generator $\tfrac12 B_\gamma$, where
\begin{equation*}
	B_\gamma f(x)=f''(x)+\frac{\gamma}{x}f'(x),\qquad x>0.
\end{equation*}
  Throughout, $\gamma{\,>\,}0$ and $\delta{\,=\,}\gamma+1$. The limit $X$ in Theorem \ref{thm:limit}  is the standard-speed Bessel process of dimension $\delta$, with generator $\tfrac12 B_\gamma$. For $t{\,>\,}0$ and any Borel set $A{\,\subseteq\,}[0,\infty)$,
$$
	\mathbb P_x(X_t\in A)=\int\limits_A p_t^\gamma(x,y)y^\gamma\,dy, 
$$
where the transition density $p_t^\gamma(x,y)$ is given by~\eqref{PGC04}
and $p_t^\gamma(0,y)=E_t^\gamma(y)$.

\begin{lemma}
	For the transition probability density $p_t^\gamma(x,y)$ the Chapman--Kolmogorov relation, i.e. the semigroup property evaluated  for any $x,y\ge 0$ and $t,s>0$ of the form
	\begin{equation}\label{CK}
		p_{t+s}^\gamma(x,y)=\int\limits_0^\infty p_t^\gamma(x,\xi)\,p_s^\gamma(\xi,y)\,\xi^\gamma d\xi,
	\end{equation}
	is valid.  Taking $x{\,=\,}0$  we obtain the integral connection between the transition density $p_t^\gamma(x,y)$ and the boundary density $p_t^\gamma(0,y)$. 
\end{lemma}
\begin{proof}
	Let us compute
	\begin{multline*}
		\int\limits_0^\infty p_t^\gamma(x,\xi)\,p_s^\gamma(\xi,y)\,\xi^\gamma d\xi=\\
		=\frac{2^{1-\gamma}\,(ts)^{-\frac{\gamma+1}{2}}}{\Gamma^2\!\left(\frac{\gamma+1}{2}\right)} e^{-\frac{x^2}{2t}-\frac{y^2}{2s}}
		\int\limits_0^\infty
		e^{-\frac{\xi^2}{2}\left(\frac1t+\frac1s\right)}
		i_{\frac{\gamma-1}{2}}\!\left(\frac{x\xi}{t}\right)
		i_{\frac{\gamma-1}{2}}\!\left(\frac{y\xi}{s}\right)
		\xi^\gamma\,d\xi=\\
		=\frac{(xy)^{-\frac{\gamma-1}{2}}}{ts}e^{-\frac{x^2}{2t}-\frac{y^2}{2s}}
		\int\limits_0^\infty
		e^{-\frac{\xi^2}{2}\left(\frac1t+\frac1s\right)}
		I_{\frac{\gamma-1}{2}}\!\left(\frac{x\xi}{t}\right)
		I_{\frac{\gamma-1}{2}}\!\left(\frac{y\xi}{s}\right)
		\xi\,d\xi. 
	\end{multline*}
	
	Using the standard Weber--Schafheitlin-type integral (see formula 2.15.20.8 in \cite{IR2})
	$$
	\int\limits_0^\infty e^{-pz^2}I_\nu(az)I_\nu(bz)\,z\,dz
	=\frac{1}{2p}\exp\!\left(\frac{a^2+b^2}{4p}\right)I_\nu\!\left(\frac{ab}{2p}\right),
	\qquad a,b,\operatorname{Re}p>0,\ \operatorname{Re}\nu>-1,
	$$
	we get
	\begin{multline*}
		\int\limits_0^\infty p_t^\gamma(x,\xi)\,p_s^\gamma(\xi,y)\,\xi^\gamma d\xi=
		\frac{(xy)^{-\frac{\gamma-1}{2}}}{t+s}e^{-\frac{x^2+y^2}{2(t+s)}} I_{\frac{\gamma-1}{2}}\left(\frac{xy}{t+s}\right)
		=\\
		=\frac{(t+s)^{-\frac{\gamma+1}{2}}}{2^{\frac{\gamma-1}{2}}\Gamma\!\left(\frac{\gamma+1}{2}\right)}
		\,
		e^{-\frac{x^2+y^2}{2(t+s)}}
		i_{\frac{\gamma-1}{2}}\!\left(\frac{xy}{t+s}\right)=p_{t+s}^\gamma(x,y).
	\end{multline*}
	The equality extends to $x=0$ or $y=0$ by continuity.
	On compact sets of $x$, the Gaussian bound from
	Theorem~\ref{Th01} for $p_t^\gamma(x,\xi)$ and the bound
	$p_s^\gamma(\xi,y)\le E_s^\gamma(0)$ from~\eqref{Tr} justify
	continuity under the integral.
\end{proof}

\subsection{Diffusion limit of the radial walk}

Iterating the generalized translation~\eqref{Tr} defines a radial
random walk. We study its limit as the steps become smaller
and more frequent. The connection between generalized convolution   and Bessel processes is classical; see \cite[Section~5, Theorem~5.1]{matysiak}. The purpose here is to obtain the SDE directly from the generalized  translation $\,^\gamma T^y$ kernel and to justify the limit at the singular  endpoint. Theorem~\ref{thm:limit} gives a path-space limit for fixed-length steps. Its proof uses the squared radius: the singular radial drift is replaced by a constant drift and a square-root diffusion coefficient.

Let $\mathbf{Y}{\,=\,}(Y_1,...,Y_\delta)$ be a
random vector uniformly distributed on the unit sphere
$S^\delta_1{\,=\,}\{y{\,\in\,}\mathbb{R}^\delta{:}|y|{\,=\,}1\}$, $\delta{\,\in\,}\mathbb{N}$, $\delta{\,\geq\,}2$.
Denote by $\sigma_{\delta}(dy)$  the area element of the unit sphere $S^{\delta}_1$. Then the integral of this measure over the whole sphere equals its total area:
$$
\sigma_{\delta}(S^{\delta}_1)
=\int\limits_{S^{\delta}_1}\sigma_{\delta}({\rm d} y)
=\frac{2\pi^{\frac{\delta}{2}}}{\Gamma\left(\frac{\delta}{2}\right)}.
$$
The unique probability measure on the sphere invariant under all rotations is
$$
\mu_\delta(dy)=\frac{\sigma_{\delta}({\rm d}y)}{ \sigma_{\delta}(S^{\delta}_1)}
$$
Let us find the probability density $q_{\delta-1}(u)$ of the distribution of the  coordinate $Y_1$ of  $\mathbf{Y}$.
Write a point of the sphere $S^\delta_1$ as $y{\,=\,}(u,y')$, where $u{\,=\,}y_1{\,\in\,}(-1,1)$ and $y'{\,\in\,}\mathbb R^{\delta-1}$ are the remaining coordinates. The condition $|y|{\,=\,}1$ gives
$
u^2+| y'|^2=1$,
$| y'|=\sqrt{1-u^2}.
$
Hence the cross-section of the sphere $S^\delta_1$ by the plane $y_1{\,=\,}u$ is a  sphere of radius $\sqrt{1-u^2}$ in $\mathbb{R}^{\delta-1}$, which we denote by $S^{\delta-1}_{\sqrt{1-u^2}}$ and
its $(\delta-1)$-dimensional area is
$$
\sigma_{\delta-1}\bigl(S^{\delta-1}_{\sqrt{1-u^2}}\bigr)=\sigma_{\delta-1}\bigl(\sqrt{1-u^2}S^{\delta-1}_1\bigr)
=(1-u^2)^{\frac{\delta-2}{2}}\,\sigma_{\delta-1}(S^{\delta-1}_1)=\frac{2\pi^{\frac{\delta-1}{2}}}{\Gamma\left(\frac{\delta-1}{2}\right)}(1-u^2)^{\frac{\delta-2}{2}}.
$$
Then, isolating the coordinate $y_1{\,=\,}u$ and differentiating $u^2{+}|y'|^2{\,=\,}1$, we get
$u\,{\rm d}u{+}y'\,{\rm d}y'{\,=\,}0,
$
whence $|{\rm d}y|^2={\rm d}u^2+|{\rm d}y'|^2={\rm d}u^2/(1-u^2)$ on the sphere
and
$$
\sigma_{\delta}({\rm d} y)
=\frac{{\rm d}u}{\sqrt{1-u^2}}\;\sigma_{\delta-1}\bigl(\sqrt{1-u^2}\,{\rm d} y'\bigr).
$$
Let us find the measure of the event $\{Y_1\in {\rm d}u\}$, i.e. the  area of the set of points $y\in S^{\delta}$ whose first coordinate $y_1$ lies in the interval ${\rm d}u$. That is,
$$
\sigma_{\delta}(Y_1{\in}du){=}\sigma_{\delta}\bigl(\{ y{\in}S^{\delta}{:} y_1{\in} du\}\bigr){=}\frac{2\pi^{\frac{\delta-1}{2}}}{\Gamma\left(\frac{\delta-1}{2}\right)}(1-u^2)^{\frac{\delta-2}{2}}\frac{{\rm d}u}{\sqrt{1-u^2}}{=}\frac{2\pi^{\frac{\delta-1}{2}}}{\Gamma\left(\frac{\delta-1}{2}\right)}(1-u^2)^{\frac{\delta-3}{2}}{\rm d}u.
$$
Therefore,
$$
\mathbb{P}(Y_1{\in}du)=q_{\delta-1}(u){\rm d}u=\frac{\sigma_{\delta}(Y_1{\in}{\rm d}u)}{ \sigma_{\delta}(S^{\delta}_1)}=\frac{\Gamma\left(\frac{\delta}{2}\right)}{\sqrt{\pi}\Gamma\left(\frac{\delta-1}{2}\right)}(1-u^2)^{\frac{\delta-3}{2}}{\rm d}u.
$$
By virtue of symmetry, we find that all other coordinates $Y_i$, $i=2,...,\delta$ of $\mathbf{Y}$ have the same probability density function. 

Returning to $\gamma$ and setting  $\gamma{\,>\,}0$, $\gamma{\,\in\,}\mathbb{R}$, 
we consider independent random variables $U_1,U_2,\ldots$ with the probability density
\begin{equation}\label{eq:angle}
	q_\gamma(u)=\frac{\Gamma\left(\frac{\gamma+1}{2}\right)}{\sqrt\pi\,\Gamma\left(\frac{\gamma}{2}\right)}
	(1-u^2)^{\frac{\gamma}{2}-1},\qquad -1<u<1.
\end{equation}

\begin{remark}
	It is known \cite{SitnikShishkina19a} that the Poisson operator of the form
	\begin{equation}
		\label{154}
		(\mathcal{P}_{\gamma}f)(x)=\int\limits_{-1}^1 q_\gamma(u)f(xu){\rm d}u=\frac{2\Gamma\left(\frac{\gamma+1}{2}\right)}{\sqrt\pi\,\Gamma\left(\frac{\gamma}{2}\right)}
		\int\limits_0^1 \left(1-u^2\right)^{\frac{\gamma}{2}-1}f(xu){\rm d}u,\qquad \gamma> 0.
	\end{equation} intertwines the second derivative and the Bessel operator: $\mathcal{P}_\gamma D^2{\,=\,}B_\gamma \mathcal{P}_\gamma$, $f{\,\in\,}C^2_{\rm ev}$. So the Poisson operator \eqref{154} kernel is a probability density of independent random vectors $U_1,U_2,\ldots$ uniformly distributed on the unit sphere.
\end{remark}

Symmetry and the beta integral give  
\begin{equation}\label{eq:angular-moments}
	\mathbb{E} U_k=0,\qquad \mathbb{E} U_k^2=\frac{1}{\gamma+1},\qquad |U_k|\le1.
\end{equation}
For $h>0$, put  $r_h=\sqrt{\delta h}$ and define 
\begin{equation}\label{eq:walk}
	X^h_{k+1}=\sqrt{(X^h_k)^2+r_h^2-2r_hX^h_kU_{k+1}},
	\qquad X^h_0=x\ge0.
\end{equation}
Conditional expectation in \eqref{eq:walk} is precisely the generalized translation ${}^{\gamma}T^{r_h}$ defined by \eqref{Tr}, because 
$\cos\varphi$ has exactly the distribution $U_{k+1}$. Here  $\varphi$ is the angle between the position vector of the previous point and the direction of the step.

Under $u{\,=\,}\cos\varphi$ the angular measure in~\eqref{Tr} has
density~\eqref{eq:angle}. Thus, for every bounded Borel $f$,
$$
\mathbb E[f(X^h_{k+1})\mid U_1,\ldots,U_k]
=({}^\gamma T^{r_h}f)(X^h_k).
$$

Let $\overline X^h$ denote linear interpolation of $X^h_k$ at times $kh$.  

\begin{samepage}
	\begin{theorem}\label{thm:limit}
		For every $\gamma>0$, $x\ge0$ and $T<\infty$, as $h\downarrow0$, the  processes $\overline X^h$ converge in distribution in $C([0,T],[0,\infty))$, with its uniform topology, to $X=\sqrt Z$, where $Z$ is the unique nonnegative strong solution of
		\begin{equation}\label{eq:squared-sde}
			\mathrm {d}Z_t=\delta {\rm d} t+2\sqrt{Z_t}{\rm d} W_t,
			\qquad Z_0=x^2,\qquad \delta=\gamma+1
		\end{equation}
		with $W_t$ a standard Brownian motion. 
		Equivalently, the limit $X$ satisfies  the stochastic differential equation
		\begin{equation}\label{eq:radial-sde}
			dX_t = \frac{\gamma}{2X_t}\,{\rm d}t + \,{\rm d}W_t,
		\end{equation}
		i.e., it is a diffusion with singular drift $\frac{\gamma}{2x}$ and constant diffusion coefficient $\sigma{\,=\,}1$.
		In integrated form,
		\begin{equation}\label{eq:radial-ide}
			X_t=x+\,W_t+\frac{\gamma}{2}\int\limits_0^t\frac{1}{X_s}{\rm d}s.
		\end{equation}
		Equation \eqref{eq:radial-ide} holds almost surely for all $t\ge0$. The integral is finite on every bounded time interval, and the zero set of $X$ has zero Lebesgue measure. The process $X$ is the standard-speed Bessel process of dimension $\delta=\gamma+1$.
	\end{theorem}
\end{samepage}
\begin{proof}
	Write $Z^h_k=(X^h_k)^2$ and let $\mathcal F_k$ be the filtration generated by $U_1,\ldots,U_k$. Squaring \eqref{eq:walk} gives the exact identity
\begin{equation}\label{eq:squared-increment}
			\Delta Z^h_k:=Z^h_{k+1}-Z^h_k
			=\delta h-2\sqrt{\delta hZ^h_k}\,U_{k+1}.
	\end{equation}
	Consequently, \eqref{eq:angular-moments} yields
\begin{equation}\label{eq:conditional-moments}
			\mathbb{E}(\Delta Z^h_k\mid\mathcal F_k)=\delta h,
			\qquad
			\operatorname{Var}(\Delta Z^h_k\mid\mathcal F_k)=4Z^h_kh.
	\end{equation}
	In particular, $M^h_{kh}=Z^h_k-x^2-\delta kh$ is a martingale with predictable quadratic variation
	\begin{equation}\label{eq:bracket}
		\langle M^h\rangle_{kh}=4h\sum_{j<k}Z^h_j.
	\end{equation}
	
	We first establish tightness. Nonnegativity and the submartingale property imply
\begin{equation}\label{eq:containment}
			\mathbb{P}\left(\max_{k\le\lceil T/h\rceil}Z^h_k\ge K\right)
			\le \frac{x^2+\delta(T+h)}{K}.
	\end{equation}
	Before the first exit from $[0,K]$, equation~\eqref{eq:squared-increment} gives
\begin{equation}\label{eq:jumps}
			|\Delta Z^h_k|\le\delta h+2\sqrt{\delta Kh}.
	\end{equation}
	For the stopped chain, optional sampling and \eqref{eq:bracket} bound the second moment of a martingale increment over a time interval of length $\theta$ by $4K(\theta+2h)$. The drift increment is at most $\delta(\theta{+}2h)$. These estimates verify the stopping-time tightness criterion \cite{aldous}; \eqref{eq:jumps} makes every limit continuous. The compact-containment bound \eqref{eq:containment} removes the stopping. The square-root map carries convergence of the squared step processes
	to convergence of the radial step processes at continuous limits.
	By~\eqref{eq:walk}, $|X^h_{k+1}-X^h_k|\le r_h$, so the linear
	interpolation $\overline X^h$ differs from the radial step process
	by at most $r_h$ in uniform norm.
	
	To identify a limit, take a compactly supported smooth function $g$ on $[0,\infty)$, with derivatives understood as restrictions from a neighbourhood of the half-line. Taylor expansion, \eqref{eq:conditional-moments}, and \eqref{eq:jumps} give, locally uniformly in $z\ge0$,
	\begin{equation}\label{eq:generator-limit}
		\frac{1}{h} \mathbb{E}\bigl[g(Z^h_{k+1})-g(z)\mid Z^h_k=z\bigr]
		=\delta g'(z)+2zg''(z)+O(\sqrt h).
	\end{equation}
	The remainder follows from $\mathbb{E}(|\Delta Z^h_k|^3\mid Z^h_k=z)=O(h^{3/2})$ on bounded state intervals. 
	If $g$ is supported in $[0,R]$ and $r_h\leq1$, the jump bound
	$|X^h_{k+1}-X^h_k|\le r_h$ implies that both generators in
	\eqref{eq:generator-limit} vanish for $z>(\sqrt R+1)^2$.
	The convergence is therefore uniform. Along any continuous
	subsequential limit, the discrete generator sums converge to
	the time integral of $\delta g'(Z_s)+2Z_s g''(Z_s)$.
	Uniform boundedness of the generators and $g$ permits passage
	to the limit in the martingale identities against bounded
	continuous functions of finitely many past values. This gives
	the martingale problem for $g\mapsto\delta g'+2zg''$.
	Localization with functions agreeing with $z$ and $z^2$ on
	bounded intervals then gives

\begin{equation}\label{eq:limit-martingale}
	Z_t=x^2+\delta t+M_t,\qquad
	\langle M\rangle_t=4\int\limits_0^t Z_s {\rm d} s.
\end{equation}
The continuous-martingale representation applied to \eqref{eq:limit-martingale} yields \eqref{eq:squared-sde}, on an enlarged probability space if necessary. This is the usual martingale-problem passage for diffusion approximations; see \cite[Chapters~4 and~7]{ethier-kurtz}. 
	Weak uniqueness for the squared-Bessel SDE identifies every
	subsequential limit~\cite[Definition~1, Eq.~(2.1)]{mackevicius}.
	
	It remains to justify taking square roots at zero. For the solution of \eqref{eq:squared-sde} started at zero, the Bessel transition density gives
	\begin{equation}\label{eq:inverse-moment}
		\mathbb{E}_0 Z_t^{-1/2}
		=\frac{\Gamma(\gamma/2)}{\sqrt{2t}\,\Gamma((\gamma+1)/2)},\qquad t>0;
	\end{equation}
	see \cite[Sections~2.2 and~3]{lawler}. Solutions driven by the same Brownian motion remain ordered: continuity and pathwise uniqueness prevent crossing. Thus \eqref{eq:inverse-moment} bounds the inverse moment for every starting point $x^2\ge0$. Hence $\int\limits_0^T Z_s^{-1/2}{\rm d} s{\,<\,}\infty$ almost surely and the zero set has zero Lebesgue measure.
	
	Applying It\^o's formula to $\sqrt{Z_t+\varepsilon}$ gives
\begin{equation}\label{eq:sqrt-regularization}
			\mathrm d\sqrt{Z_t+\varepsilon}
			=\sqrt{\frac{Z_t}{Z_t+\varepsilon}}{\rm d} W_t
			+\left(\frac{\gamma}{2\sqrt{Z_t+\varepsilon}}
			+\frac{\varepsilon}{2(Z_t+\varepsilon)^{3/2}}\right){\rm d} t.
	\end{equation}
	
	As $\varepsilon\downarrow0$, the last drift term in \eqref{eq:sqrt-regularization} vanishes by dominated convergence, dominated off the zero set by $Z_t^{-1/2}$.
	So \eqref{eq:sqrt-regularization} gives $\mathrm d\sqrt{Z_t}
		=dW_t+\frac{\gamma}{2\sqrt{Z_t}}\,\mathrm dt$ when
	$\varepsilon\downarrow0$ which is \eqref{eq:radial-sde} since $\sqrt{Z_t}=X_t$.
The stochastic integrals converge to $W_t$ in $L^2$ for each fixed $t$, by It\^{o}'s isometry. The remaining drift integral converges by dominated convergence, using the integrability established from \eqref{eq:inverse-moment}. Thus \eqref{eq:radial-ide} holds almost surely at all rational times and hence, by continuity, at all $t\ge0$.
\end{proof}

The boundary choice is part of this construction. For $\gamma\ge1$, zero is not reached from a positive starting point. For $0<\gamma<1$, the process reaches zero but leaves it instantaneously and spends zero Lebesgue time there \cite[Sections~2--3]{lawler}. Thus \eqref{eq:walk} selects the conservative Bessel extension. Killing at zero would give a different semigroup. The endpoint $\gamma=0$ can be treated by replacing \eqref{eq:angle} with equal masses at $-1$ and $1$; its radial limit is reflected Brownian motion and requires a reflection term in place of \eqref{eq:radial-sde}.

Away from zero, the generator of the diffusion in \eqref{eq:radial-sde} is $\tfrac12 B_\gamma$. On smooth even test functions, this differential expression extends continuously to zero with value $\tfrac{\gamma+1}{2}f''(0)$. With the conservative boundary choice, its transition semigroup is $G_t^\gamma$ \eqref{PGC}. In particular, Theorem~\ref{thm:limit} implies, for every bounded continuous $f$ and fixed $x,t\ge0$,
\begin{equation*}	\lim_{h\downarrow0}
	\left({}^{\gamma}T^{\sqrt{(\gamma+1)h}}\right)^{\lfloor t/h\rfloor}f(x)
	=\mathbb{E}_x f(X_t)=G_t^\gamma f(x).
\end{equation*}

\subsection{Reproducing kernel Hilbert space}

M\"ollers identifies the image of the Bessel heat transform on symmetric
cones as a weighted Bergman space and treats the positive real line
explicitly~\cite[Theorem~2.11 and Section~3]{Moellers2014}.
We describe the half-line heat image through its reproducing kernel and an
orthogonal basis obtained from the backward Laguerre polynomials.

For $t>0$, the heat transform $\mathcal W_t^\gamma$ on $L_2^\gamma$ is given by the symmetric-kernel representation~\eqref{PGC03}.
$$
\mathcal{W}^\gamma_t[f(x)](\xi)=\mathcal{W}^\gamma_t f=\int\limits_0^\infty f(x) \,^\gamma T_\xi^x E^\gamma_t(\xi)x^\gamma dx=  \frac{2^{\frac{1-\gamma}{2}}}{  \Gamma\left(\frac{\gamma + 1}{2}\right)}t^{-\frac{\gamma+1}{2}} \int\limits_0^\infty f(x) \,^\gamma T_\xi^x e^{-\frac{\xi^2}{2t}}x^\gamma dx, 
$$
which is \eqref{PGC}.

In order to identify the image space of the integral transform $\mathcal{W}^\gamma_t$, we consider the Hermitian form 
$$
K_\gamma(x,y;t)=\int\limits_0^\infty \,{}^\gamma {T}_x^zE^\gamma_t(x)\,{}^\gamma {T}_y^z E^\gamma_t(y)\,z^\gamma\,dz.
$$
Applying \eqref{CK} with $t=s$ gives
$$
K_\gamma(x,y;t)=\frac{t^{-\frac{\gamma+1}{2}}e^{-\frac{x^2+y^2}{2t}}}{2^{\gamma}  \Gamma\left(\frac{\gamma + 1}{2}\right)} \,^\gamma T^y_x  e^{\frac{x^2}{4t}}=\frac{t^{-\frac{\gamma+1}{2}}e^{-\frac{x^2+y^2}{4t}}}{2^{\gamma}  \Gamma\left(\frac{\gamma + 1}{2}\right)} {i}_{\frac{\gamma-1}{2}}\left(\frac{xy}{2t}\right).
$$
The kernel $K_\gamma(x,y;t)$ can be analytically extended to $\mathbb{C}^2$ by $x$ and $y$.
and $K_\gamma(z,\overline{\zeta};t){\,=\,}p_{2t}^\gamma(z,\overline{\zeta})$.

For $t{\,>\,}0$, give the image of $\mathcal W_t^\gamma$ the norm
$\|\mathcal W_t^\gamma f\|_{\mathcal H_{K_\gamma}}{\,=\,}\|f\|_{2,\gamma}$.
The strictly positive Hankel multiplier in
Theorem~\ref{thm:three-bessel-representations} makes
$\mathcal W_t^\gamma$ injective, so this norm is well defined.

The image $\mathcal{W}^\gamma_t f$ is analytically extended to the  first quadrant of the complex plane  $z=x+iy$, 
$x\geq0$, $y\geq 0$. 

The images $F$ of the integral transform $\mathcal{W}^\gamma_tf$
for $f\in L^\gamma_2(\mathbb{R}_+)$ form 
the Hilbert space $\mathcal{H}_{K_\gamma}$ that admits the reproducing kernel $K_\gamma(x,y;t)$. 

If we denote the analytic extension of $\mathcal{W}^\gamma_t f$ by $u(z,t)=\mathcal{W}^\gamma_t[f(\zeta)](z)$, we have the following norm. 
$$
\| u(z, t) \|_{\mathcal{H}_{K_\gamma}}^2 = \frac{2^{\frac{1-\gamma}{2}}}{  \Gamma\left(\frac{\gamma + 1}{2}\right)}t^{-\frac{\gamma+1}{2}} \int\limits_0^\infty  \int\limits_0^\infty  |u(z,t)|^2   e^{-\frac{y^2}{2t}}x^\gamma y^\gamma dxdy,\qquad z=x+iy.
$$

 The Gaussian
factors in \eqref{PGC04} give
$$
p_t^\gamma(x,y)E_t^\gamma(y)
=E_{2t}^\gamma(x)\,p_{t/2}^\gamma(x/2,y).
$$
Integrating against $q_n(y,t/2)y^\gamma\,\mathrm{d}y$ and using
$G_{t/2}^\gamma q_n(\cdot,t/2)=p_n$ gives
$$
\mathcal W_t^\gamma[E_t^\gamma q_n(\cdot,t/2)](z)
=4^{-n}E_{2t}^\gamma(z)p_n(z).
$$
Since $(E_t^\gamma)^2=E_{2t}^\gamma(0)E_{t/2}^\gamma$,
Laguerre orthogonality and completeness imply that the
inputs form an orthogonal basis of $L_2^\gamma$. Their
images therefore form an orthogonal basis of
$\mathcal H_{K_\gamma}$.

\section{Conclusion}\label{sec13}

The article develops a unified umbral, analytic, and probabilistic framework for the Bessel operator.
The Bessel and creation operators represent the Weyl algebra on
even polynomials. They give a Heisenberg group representation on
the space of entire functions constructed in
Section~\ref{sec:abstr-repr-weyl}. The ladder rules give the
polynomial resolution of the identity and the generating function.
The finite translation formula gives the addition theorem for
normalized Bessel functions.

On $L_p^\gamma$ for $1\leq p<\infty$, the heat operators form a
strongly continuous contraction semigroup. Its generator is the
closure of $\tfrac12 B_\gamma$ on even Schwartz functions. The
generalized translation of the heat kernel from zero gives its transition
density with respect to $y^\gamma\,dy$.

Theorem~\ref{thm:three-bessel-representations} describes the
same Bessel heat evolution through the finite umbral action on
even polynomials, the Hankel multiplier on $L_2^\gamma$, and
expectation along the conservative Bessel process. For initial
data $x^{2n}$, all three calculations give the generalized
Laguerre formula \eqref{PolS}. Inserting the umbral resolution
of the identity between two heat steps gives composition on
polynomial tests. Moment determinacy extends this identity to
the transition measures, yielding the Chapman--Kolmogorov
relation \eqref{CK}. The radial walk built from the generalized
translation converges, including when started at zero, to the
standard-speed Bessel process. The squared-radius limit
satisfies the stochastic differential equation
\eqref{eq:squared-sde}.

The backward Laguerre polynomials give martingales along the
diffusion. Multiplying $q_n(\cdot,t/2)$ by $E_t^\gamma$ and
applying the heat transform gives a scalar multiple of
$E_{2t}^\gamma p_n$. These functions form an orthogonal basis
of the analytic heat image. The umbral coefficients after
removing the Gaussian factor $e^{-z^2/(4t)}$ give the explicit
norm in the reproducing-kernel Hilbert space.

\section*{Declarations}

The work of the third author is an output of a research project HSE-BR-2025-39 implemented as part of the 
Basic Research Program at HSE University.

\end{document}